\documentclass[11pt,a4paper]{article}
\usepackage[margin=25mm,headheight=15pt]{geometry}
\usepackage{iftex}
\ifPDFTeX
  \usepackage[T1]{fontenc}
  \usepackage{lmodern}
\else
  \usepackage{fontspec}
\fi
\usepackage{amsmath,amssymb,amsthm,mathtools,bm}
\usepackage{xeCJK}
\usepackage{booktabs,array,enumitem,fancyhdr,xcolor}
\usepackage[unicode,colorlinks=true,linkcolor=blue!45!black,citecolor=blue!45!black,urlcolor=blue!45!black]{hyperref}
\allowdisplaybreaks[2]
\numberwithin{equation}{section}
\newtheorem{theorem}{Theorem}[section]
\newtheorem{lemma}[theorem]{Lemma}
\newtheorem{proposition}[theorem]{Proposition}

\theoremstyle{definition}\newtheorem{definition}[theorem]{Definition}
\theoremstyle{remark}\newtheorem{remark}[theorem]{Remark}
\newcommand{\E}{\mathcal E}\newcommand{\F}{\mathcal F}\newcommand{\R}{\mathbb R}
\newcommand{\dd}{\,\mathrm d}\newcommand{\norm}[1]{\left\lVert#1\right\rVert}
\newcommand{\ip}[2]{\langle#1,#2\rangle}
\newcommand{\one}{\mathbf 1}\newcommand{\osc}{\operatorname{osc}}
\newcommand{\supp}{\operatorname{supp}}

\AtEndDocument{
		\bigskip{\footnotesize%
				\textsc{School of Mathematics and Statistics, Beijing Technology and Business University, Beijing
					102488, China}  \par  
				\textit{E-mail address}: \texttt{dwchang@btbu.edu.cn} \par
			}
		\bigskip{\footnotesize%
				\textsc{School of Mathematics, Hangzhou Normal University, Hangzhou 310036, China} \par  
				\textit{E-mail address}: \texttt{gaojin@hznu.edu.cn} \par
			}
		\bigskip{\footnotesize%
				\textsc{Department of Mathematical Sciences, Tsinghua University, Beijing 100084, China}  \par  
				\textit{E-mail address}: \texttt{songyj24@mails.tsinghua.edu.cn} \par
			}
	}

\title{The Davies method for heat kernel upper bounds of Dirichlet forms on doubling metric measure spaces}
\author{Diwen Chang, Jin Gao and Yijun Song}
\date{}
\begin{document}\maketitle
\begin{abstract}
In this paper, we consider the heat kernel upper bounds of a regular conservative symmetric Dirichlet form without killing on a doubling metric measure space. For any $\beta>0$, we use the Davies method to show that a stable-like heat kernel upper bound is equivalent to the conjunction of an on-diagonal upper bound, a cutoff inequality on concentric balls and a pointwise upper bound for the jump kernel.
In the strongly local case, for $\beta>1$, the sub-Gaussian upper bound is equivalent to the conjunction of the on-diagonal upper bound and the cutoff inequality. The key point is that we derive the anchored Nash inequality from logarithmic
cutoff weights and apply it to the perturbed semigroup.
\end{abstract}
\tableofcontents

\section{Introduction}\label{sec:intro}

The exponential perturbation method, now usually called the Davies method, was introduced by E.~B. Davies in the 1980s \cite{Davies87,Davies88,Davies} in order to prove Gaussian upper bounds for heat kernels of second order elliptic operators. Its symmetric Markov semigroup formulation, and its relation to Nash and logarithmic Sobolev inequalities, were developed by Carlen, Kusuoka and Stroock \cite{CKS}.

On Riemannian manifolds the method has become a standard tool. Davies \cite{Davies} applied it to the Laplace-Beltrami operator and to Schr\"odinger operators; the same conjugation argument, combined with Nash inequalities \cite{Cou96} or with the doubling and Poincar\'e conditions \cite{SC02}, yields Gaussian bounds for uniformly elliptic operators; and on arbitrary manifolds Grigor'yan \cite{Gri97} obtained Gaussian upper bounds from volume doubling and a relative Faber-Krahn inequality, without curvature assumptions. The method has also been extended to non-local operators.  Murugan and Saloff-Coste \cite{MS17} treated anomalous diffusions on metric measure spaces, and \cite{MS19} the corresponding jump processes on graphs.
Hu and Li gave a unified approach to obtaining heat kernel upper bounds for both
the non-local and the local Dirichlet forms. Further applications and references may be found in \cite{CKKW21,Gao20}.

On a general metric measure space a pointwise gradient need not be available. We use $\int u^2\,d\Gamma(\phi)$ in place of $\int u^2|\nabla\phi|^2\,d\mu$. For the jump part the usual chain rule does not apply. Moreover, the volume $V(x,r)$ need not behave like a power of $r$. Two lines of research address these difficulties. The first replaces the gradient condition by a cutoff Sobolev inequality introduced by Andres and Barlow \cite{AB}, variants of which are used in \cite{MS17,GHL,CKW,HLiu,GHH18}. The second line, which is the one relevant here, develops the Davies method itself on metric measure spaces. Besides \cite{MS17,MS19}, we mention the upper bounds on doubling spaces of Grigor'yan and Hu \cite{GH14}, and the characterizations of stable-like bounds obtained by Chen, Kumagai and Wang \cite{CKW} and by Hu and Liu \cite{HLiu}.

The closest result to the present paper is due to Hu and Li \cite{HL}. They used a cutoff inequality on balls, denoted ($\mathrm{CIB}$) below, in which the cutoff function depends only on the pair of concentric balls and the right-hand side is integrated over the whole space, and they showed that this inequality, together with an on-diagonal bound and a pointwise bound for the jump kernel, characterizes stable-like upper bounds for the heat kernel, and gives sub-Gaussian bounds in the strongly local case. The Davies method works because of two features of ($\mathrm{CIB}$): its inequality is exactly what the conjugation produces, and its cutoff, chosen
before $u$ is known, can be averaged over $N$ layers to lower the energy
coefficient to $4C_1/N$ under $(J_{\le})$ (Proposition~\ref{prop:selfimprove}). Gao \cite{Gao20} also applied the Davies method to obtain heat kernel
upper bounds on ultrametric spaces, where ($\mathrm{CIB}$) holds under (VD) and $(J_{\le})$.

On a general doubling space, the volume may grow at different rates in different regions. In the near-diagonal region the upper bound is normalized by $V(x,t^{1/\beta})^{-1}$.
We use this normalization in the following two equivalences.
For every $\beta>0$, the stable-like upper bound is equivalent to the conjunction of an on-diagonal upper bound, a cutoff inequality on concentric balls and a pointwise upper bound for the jump kernel (Theorem~\ref{thm:nonlocal}). For a strongly local form and $\beta>1$, the sub-Gaussian upper bound is equivalent to the conjunction of the first two conditions (Theorem~\ref{thm:local}).

There are three differences from \cite{HL}. First, we assume (VD) and retain the actual ball volumes in the heat kernel bounds. Second, we use logarithmic cutoff weights to derive the Nash inequality. Third, to estimate the contribution of the long jumps, we apply the truncated semigroup to $V(\cdot,\rho)^{-1}$ (Lemma~\ref{lem:moving}). 

The paper is organized as follows. In Section~\ref{sec:prelim}, we give the setting and state the main results. In Section~\ref{sec:nash}, we prove the anchored Nash inequality. In Section~\ref{sec:davies}, we use the Davies estimate for the truncated semigroup. In Section~\ref{sec:heat}, we prove Theorem~\ref{thm:nonlocal} and Theorem~\ref{thm:local}. Auxiliary tools are collected in Appendix~\ref{app:tools}.

\section{Preliminaries and main results}\label{sec:prelim}

\subsection{Metric measure spaces and Dirichlet forms}\label{sec:mm}

Let $(M,d)$ be a locally compact separable metric space whose closed balls are compact, and let $\mu$ be a Radon measure on $M$ with full support. We do not assume that $M$ is unbounded. For $x\in M$ and $r>0$ let $B(x,r)$ be the open ball of radius $r$ centred at $x$, and set
\[
V(x,r):=\mu(B(x,r)).
\]
We assume that $\mu$ satisfies the volume doubling property (VD): there is $C_D\ge1$ such that
\begin{equation}\label{eq:vd}
V(x,2r)\le C_D\,V(x,r),\qquad x\in M,\ r>0. \tag{VD}
\end{equation}
In particular $0<V(x,r)<\infty$ for all $x$ and $r$. A standard consequence of (VD) is the volume comparison estimate: there is $\alpha>0$, depending only on $C_D$, such that
\begin{equation}\label{eq:volcompare}
\frac{V(x,R)}{V(y,r)}\le C\left(\frac{R+d(x,y)}{r}\right)^{\alpha}
\end{equation}
for all $x,y\in M$ and $0<r\le R$. We fix such a number $\alpha$ once and for all and call it the volume exponent. Combining (VD) and \eqref{eq:volcompare} we shall use the following two elementary consequences:
\begin{enumerate}[label=(\roman*),leftmargin=2.4em,itemsep=.1em]
\item if $d(x,y)\le R$, then $V(x,R)\le C\,V(y,R)$ and $V(y,R)\le C\,V(x,R)$, with $C$ depending only on $C_D$ and $\alpha$;
\item if $0<r\le R$, then
\begin{equation}\label{eq:Vmonotone}
V(x,r)\le V(x,R)\le C\left(\frac{R}{r}\right)^{\alpha}V(x,r).
\end{equation}
\end{enumerate}

Let $(\E,\F)$ be a regular conservative symmetric Dirichlet form on $L^2(M,\mu)$; we refer to \cite{FOT} for the theory. We write $P_t=e^{-t \mathcal{L}}$ for the associated semigroup, $\mathcal{L}$ for its non-negative self-adjoint generator, and $\F(U)$ for the closure in $\F$ of $\F\cap C_c(U)$, where $U\subset M$ is open. By the Beurling-Deny decomposition \cite[Theorem 3.2.1]{FOT}, the form splits uniquely into three parts,
\begin{equation}\label{eq:bd}
\E(u,v)=\E^{(L)}(u,v)+\E^{(J)}(u,v)+\E^{(K)}(u,v).
\end{equation}
We use quasi-continuous versions of functions in $\F$ in integrals against the measures in the Beurling-Deny decomposition and against energy measures. The three summands carry the following names and measures. The first, $\E^{(L)}$, is the \emph{diffusion part}, also called the \emph{strongly local part}; it is described by its energy measure $\Gamma^{(L)}$, and it is strongly local in the sense that $\E^{(L)}(u,v)=0$ whenever $u,v\in\F$ and $v$ is constant on a neighbourhood of $\supp u$. The second, $\E^{(J)}$, is the \emph{jump part}; it corresponds to a symmetric Radon measure $j$ on $M\times M$ off the diagonal,
\begin{equation}\label{eq:jump}
\E^{(J)}(u,v)=\int_{M\times M\setminus\mathrm{diag}}\big(u(x)-u(y)\big)\big(v(x)-v(y)\big)\,dj(x,y).
\end{equation}
The third, $\E^{(K)}$, is the \emph{killing part}; it corresponds to a Radon measure $k$ on $M$,
\begin{equation}\label{eq:killing}
\E^{(K)}(u,v)=\int_M u(x)v(x)\,dk(x).
\end{equation}

The strongly local part is described by its energy measure: for $u\in\F\cap L^\infty$ the measure $\Gamma^{(L)}(u)$ is defined by
\begin{equation}\label{eq:gammadef}
\int_M\phi\,d\Gamma^{(L)}(u)=\E^{(L)}(u\phi,u)-\frac12\E^{(L)}(u^2,\phi),\qquad \phi\in\F\cap C_c(M),
\end{equation}
where for general $u\in\F$ we define $\Gamma^{(L)}(u)$ by approximation with $(-n)\vee(u\wedge n)$ in the form norm. The measure $\Gamma^{(L)}(u,v)$ is obtained by polarization, and $\Gamma^{(L)}(u)(M)=\E^{(L)}(u,u)$. For $u,v,w\in\F\cap L^\infty$ the measure $\Gamma^{(L)}$ has the following properties:
\begin{enumerate}[label=(\roman*),leftmargin=2.4em,itemsep=.1em]
\item strong locality: $\Gamma^{(L)}(u)$ does not charge sets on which $u$ is constant;
\item the Leibniz rule: $d\Gamma^{(L)}(uv,w)=u\,d\Gamma^{(L)}(v,w)+v\,d\Gamma^{(L)}(u,w)$;
\item the chain rule: $d\Gamma^{(L)}(F(u),v)=F'(u)\,d\Gamma^{(L)}(u,v)$ for $F\in C^1(\R)$ with $F(0)=0$;
\item the Cauchy-Schwarz inequality: $\big|\Gamma^{(L)}(u,v)\big|\le\Gamma^{(L)}(u)^{1/2}\Gamma^{(L)}(v)^{1/2}$ in the sense of measures.
\end{enumerate}

In the present paper we only consider the case $k\equiv0$. Conservativeness is assumed above. For $u\in\F$ and Borel $A\subset M$ put $\Gamma^{(J)}(u)(A)=\int_{(A\times M)\setminus\mathrm{diag}}(u(x)-u(y))^2\,dj(x,y)$ and $\Gamma(u)=\Gamma^{(L)}(u)+\Gamma^{(J)}(u)$. When $2j$ has a density with respect to $\mu\times\mu$ off the diagonal, we denote a symmetric version of this density by $J(x,y)$ and call it the jump kernel. We put $J(x,x)=0$. With our normalization $2\,dj(x,y)=J(x,y)\,d\mu(x)\,d\mu(y)$ off the diagonal,
\begin{equation}\label{eq:jumpkernel}
\E^{(J)}(u,v)=\frac12\int_M\int_M\big(u(x)-u(y)\big)\big(v(x)-v(y)\big)J(x,y)\,d\mu(y)\,d\mu(x).
\end{equation}
In this case the energy measure $\Gamma(u)$ is given by
\begin{equation}\label{eq:gamma}
d\Gamma(u)(x)=d\Gamma^{(L)}(u)(x)+\frac12\Big(\int_M\big(u(x)-u(y)\big)^2J(x,y)\,d\mu(y)\Big)d\mu(x),
\end{equation}
so that $\Gamma=\Gamma^{(L)}+\Gamma^{(J)}$ and $\Gamma(u)(M)=\E(u,u)$; equivalently, for $u\in\F\cap L^\infty$, $\Gamma(u)$ is obtained from the identity \eqref{eq:gammadef} by replacing $\E^{(L)}$ with $\E$.

\subsection{The jump kernel and the cutoff inequality on balls}\label{sec:jumpkernel}

For $\beta>0$ we introduce the following upper bound for the jump kernel.
\begin{definition}\label{def:J}
Condition $(J_{\le})$ means that the jump kernel exists and has a symmetric version satisfying
\begin{equation}\label{eq:jupper}
J(x,y)\le\frac{C}{V(x,d(x,y))\,d(x,y)^{\beta}},\qquad x\ne y,\tag{$J_{\le}$}
\end{equation}
with $C$ independent of $x,y$. Whenever $(J_{\le})$ is assumed, we use such a version.
\end{definition}
Under $(J_{\le})$, for $\rho>0$ let $\E_\rho$ be the form obtained by retaining only the jumps of length less than $\rho$:
\begin{equation}\label{eq:Erho}
\E_\rho(u,v)=\E^{(L)}(u,v)+\frac12\int_M\int_{B(x,\rho)}
\big(u(x)-u(y)\big)\big(v(x)-v(y)\big)J(x,y)\,d\mu(y)\,d\mu(x).
\end{equation}
By \eqref{eq:formdiff} below, the form norms of $\E_\rho$ and $\E$ on $\F$ are equivalent for fixed $\rho$. Thus $(\E_\rho,\F)$ is closed and regular, and the Markov property follows from \eqref{eq:Erho}. We denote by $Q_t$ the semigroup of $\E_\rho$ and by $q_t$ its heat kernel, whenever the kernel exists. We write $\Gamma_\rho$ for the energy measure of $\E_\rho$; by \eqref{eq:gamma},
\begin{equation}\label{eq:gammarho}
d\Gamma_\rho(\psi)(x)=d\Gamma^{(L)}(\psi)(x)+\frac12\Big(\int_{B(x,\rho)}\big(\psi(x)-\psi(y)\big)^2J(x,y)\,d\mu(y)\Big)d\mu(x),
\end{equation}
so that $\Gamma_\rho(\psi)(M)=\E_\rho(\psi,\psi)$. The long jumps are estimated in Proposition~\ref{prop:tail}.

We use the following version of the cutoff inequality of Hu and Li \cite{HL}. We write $U\Subset W$ if $\overline U$ is compact and $\overline U\subseteq W$. In particular, the two concentric balls below may coincide. A cutoff function for a pair of concentric balls $B_R\Subset B_{R+r}$ is a function $\phi\in\F$ with $0\le\phi\le1$, $\phi=1$ quasi-everywhere on $B_R$ and $\phi=0$ quasi-everywhere outside $B_{R+r}$.

\begin{definition}\label{def:cib}
We say that the cutoff inequality on concentric balls ($\mathrm{CIB}$) holds if there exist constants $C_1\ge0$ and $C_2>0$ such that for every $x_0\in M$ and $R,r>0$ there is a cutoff $\phi$ for $B(x_0,R)\Subset B(x_0,R+r)$, independent of $u$, satisfying
\begin{equation}\label{eq:cib}
\int_M u^2\,d\Gamma(\phi)\le C_1\E(u,u)+C_2r^{-\beta}\norm u_2^2,
\qquad u\in\F\cap L^\infty . \tag{$\mathrm{CIB}$}
\end{equation}
\end{definition}

Our convention for cutoffs gives the same condition, up to constants, as that in \cite{HL} with the restriction $R+r<R_0$ removed, where $R_0\in(0,\operatorname{diam} M]$ is the localization parameter. Indeed, cutoffs in $\F(B_{R+r})$ vanish quasi-everywhere outside $B_{R+r}$ by quasi-everywhere convergence of a subsequence of the defining approximations. Conversely, apply ($\mathrm{CIB}$) to $B_{R+r/3}\Subset B_{R+2r/3}$. The resulting function $\phi$ is one quasi-everywhere on a neighbourhood of $\overline{B_R}$, and the new coefficient of $r^{-\beta}$ is $3^\beta C_2$. 
	Moreover, $\phi\in\F(B_{R+r})$. Indeed, by
	\cite[Theorem 4.4.3(i)]{FOT}, for any open set $U\subset M$,
	\[
	\F(U)=\{u\in\F:u=0\ \text{q.e. on }M\setminus U\}.
	\]
	The assertion follows from the fact that $\phi=0$ q.e.
	on $M\setminus B_{R+2r/3}$.

Two features of this definition are important for what follows. The cutoff $\phi$ is chosen after the pair of balls is given and must work for every $u$; and the right-hand side is integrated over the whole space, not over the annulus. Both features are exactly what the conjugation argument produces, and both are needed in the iteration of Section~\ref{sec:davies}.
The constant $C_1$ in ($\mathrm{CIB}$) may be large, while the iteration of Section~\ref{sec:davies} needs, at level $p$, a cutoff whose energy coefficient is smaller than $1/p$. The following self-improvement property of ($\mathrm{CIB}$) supplies such cutoffs; its statement and proof are given in Proposition~\ref{prop:selfimprove}, where the averaged cutoff is constructed.

\subsection{Heat kernel bounds}\label{sec:hk}

Let $P_t=e^{-t \mathcal{L}}$ be the semigroup of $(\E,\F)$. We say that $P_t$ has a heat kernel if there is a measurable function $p_t(x,y)\ge0$ on $(0,\infty)\times M\times M$ such that $P_tf(x)=\int_Mp_t(x,y)f(y)\,d\mu(y)$ for each $t>0$, each $f\in L^2(M,\mu)$ and $\mu$-almost every $x$. If the kernel exists, then $p_t(x,y)=p_t(y,x)$ for $(\mu\times\mu)$-almost all $(x,y)$. On the diagonal we always use
\[
p_t(x,x):=\int_M p_{t/2}(x,z)^2\,d\mu(z),
\]
which is independent of the version for $\mu$-almost every $x$ and may initially be infinite. The semigroup identity and the Cauchy-Schwarz inequality give
\begin{equation}\label{eq:twodue}
p_{t+s}(x,y)=\int_Mp_t(x,z)p_s(z,y)\,d\mu(z),
\qquad
p_t(x,y)\le\sqrt{p_t(x,x)p_t(y,y)}
\end{equation}
for all $s,t>0$ and $(\mu\times\mu)$-almost every $(x,y)$. We use this product-measure convention for almost all pairs throughout.

\begin{definition}\label{def:hk}
Let $\beta>0$.
\begin{enumerate}[label=\textup{(\alph*)},leftmargin=2.4em,itemsep=.15em]
\item  We say on-diagonal upper bound ($\mathrm{DUE}$) holds if the kernel exists and
\begin{equation}\label{eq:due}
p_t(x,x)\le\frac{C}{V(x,t^{1/\beta})}  \tag{DUE}
\end{equation}
for all $t>0$ and $\mu$-almost all $x\in M$.
\item We say stable-like heat kernel upper bound ($\mathrm{UE}$) holds if the kernel exists and
\begin{equation}\label{eq:ue}
p_t(x,y)\le C\bigg[\frac{1}{\sqrt{V(x,t^{1/\beta})V(y,t^{1/\beta})}}
\wedge\frac{t}{\sqrt{V(x,d(x,y))V(y,d(x,y))}\,d(x,y)^\beta}\bigg] \tag{UE}
\end{equation}
for all $t>0$ and $\mu$-almost all $x,y\in M$, with the second term understood as $+\infty$ when $x=y$.
\item For $\beta>1$, we say the sub-Gaussian heat kernel upper bound $(\mathrm{UE}_{\mathrm{loc}})$ holds if the kernel exists and
\begin{equation}\label{eq:ueloc}
p_t(x,y)\le\frac{C}
{\sqrt{V(x,t^{1/\beta})V(y,t^{1/\beta})}}\exp\left(-c\left(\frac{d(x,y)}{t^{1/\beta}}\right)^{\frac{\beta}{\beta-1}}\right) \tag{UE$_{\text{loc}}$}
\end{equation}
for all $t>0$ and $\mu$-almost all $x,y\in M$.
\end{enumerate}
\end{definition}
Both \eqref{eq:ue} and \eqref{eq:ueloc} imply \eqref{eq:due}. Indeed, put $s=(t/2)^{1/\beta}$. Under either bound, $p_{t/2}(x,z)\le C/V(x,s)$ for almost all $(x,z)$. For \eqref{eq:ue} use volume comparison when $d(x,z)\le s$ and the second term otherwise. For \eqref{eq:ueloc} the exponential absorbs the factor $(1+d(x,z)/s)^{\alpha/2}$ from \eqref{eq:volcompare}. Thus, by (VD),
\[
p_t(x,x)\le\frac{C}{V(x,s)}\int_M p_{t/2}(x,z)\,d\mu(z)
\le\frac{C}{V(x,t^{1/\beta})}
\]
for $\mu$-almost every $x$.
If $V(x,r)\asymp r^\alpha$ uniformly for $x\in M$ and all $r>0$, then \eqref{eq:due}, \eqref{eq:ue} and, for $\beta>1$, \eqref{eq:ueloc} take the respective forms
\begin{align*}
&p_t(x,x)\le\frac{C}{t^{\alpha/\beta}},\\
&p_t(x,y)\le\frac{C}{t^{\alpha/\beta}}\Big(1+\frac{d(x,y)}{t^{1/\beta}}\Big)^{-(\alpha+\beta)},\\
&p_t(x,y)\le\frac{C}{t^{\alpha/\beta}}\exp\left(-c\left(\frac{d(x,y)}{t^{1/\beta}}\right)^{\frac{\beta}{\beta-1}}\right),
\end{align*}
which agree, up to constants, with the corresponding bounds in \cite{HL} for $R_0=\infty$. In particular, the first of these bounds implies $p_t(x,y)\le Ct^{-\alpha/\beta}$ by \eqref{eq:twodue}. Conversely, the latter bound at time $t/2$ gives the first one by the diagonal convention and the sub-Markov property. The all-scale power law is used only for this comparison. In \eqref{eq:due}-\eqref{eq:ueloc} we retain the volumes of the balls themselves. These bounds involve no localization factor $e^{ct/R_0^\beta}$ and apply also when $M$ is bounded.

\subsection{Main results}\label{sec:main}

\begin{theorem}[Non-local case]\label{thm:nonlocal}
Let $(M,d,\mu)$ satisfy (VD) and let $(\E,\F)$ be a regular conservative symmetric Dirichlet form with $k\equiv0$. Fix $\beta>0$. Then the following are equivalent:
\begin{enumerate}[label=\textup{(\roman*)},leftmargin=2.4em,itemsep=.1em]
\item ($\mathrm{DUE}$), ($\mathrm{CIB}$) and $(J_{\le})$ hold;
\item ($\mathrm{UE}$) holds.
\end{enumerate}
\end{theorem}

\begin{theorem}[Strongly local case]\label{thm:local}
Let $(M,d,\mu)$ satisfy (VD) and let $(\E,\F)$ be a regular conservative symmetric Dirichlet form with $k\equiv0$ and $j\equiv0$. Fix $\beta>1$. Then the following are equivalent:
\begin{enumerate}[label=\textup{(\roman*)},leftmargin=2.4em,itemsep=.1em]
\item ($\mathrm{DUE}$) and ($\mathrm{CIB}$) hold;
\item $(\mathrm{UE}_{\mathrm{loc}})$ holds.
\end{enumerate}
\end{theorem}

\begin{remark}\label{rem:profile}
For $x\ne y$, (VD) gives $V(x,d(x,y))\asymp V(y,d(x,y))$, and in the near region $d(x,y)\le t^{1/\beta}$ the two time-scale volumes are comparable. For $d(x,y)>t^{1/\beta}$ the distance term is at most the time-scale term by volume monotonicity. Hence \eqref{eq:ue} is equivalent to
\[
p_t(x,y)\le C\left(\frac{1}{V(x,t^{1/\beta})}\wedge\frac{t}{V(x,d(x,y))d(x,y)^\beta}\right).
\]
On the diagonal the second term is again understood as $+\infty$. We use the symmetric normalization in \eqref{eq:ue} throughout.
\end{remark}

\begin{remark}\label{rem:notnew}
Our proof under (VD) avoids the passage from a Nash inequality on a ball to an upper bound for the Dirichlet heat kernel on that ball. For this passage see \cite[Lemma 5.5]{GH14} and \cite[Proposition 7.3, (2) $\Rightarrow$ (3)]{CKW}. Under the two-sided bound $V(x,r)\asymp r^\alpha$ for all $x\in M$ and $r>0$, the equivalences in Theorems~\ref{thm:nonlocal} and~\ref{thm:local} correspond to the main result of \cite{HL} with $R_0=\infty$.
\end{remark}

\section{The anchored Nash inequality}\label{sec:nash}

The product of this section is the anchored Nash inequality in which the mass is measured against the logarithmic weight $e^{L}$. To obtain it we first prove a weighted inequality, which is a consequence of ($\mathrm{DUE}$), and then construct the logarithmic weights by summing averaged cutoffs over dyadic scales.

\subsection{Self-improvement of \texorpdfstring{$\mathrm{CIB}$}{CIB}}\label{sec:CIB}

For related tail estimates, see \cite[Lemma 2.1(i)]{CK08}, \cite{GHH18} and \cite[Lemma 2.1]{CKW}. For the estimate of $\E-\E_\rho$, compare \cite[(2.3)]{CKW}. Here we remove the jumps of length at least $\rho$.

\begin{proposition}\label{prop:tail}
	Assume \eqref{eq:vd} and $(J_{\le})$. Then for every $\rho>0$ and $x\in M$,
	\begin{equation}\label{eq:tailJ}
		\int_{B(x,\rho)^c}J(x,y)\,d\mu(y)\le C\rho^{-\beta},
	\end{equation}
	and for every $f\in\F$,
	\begin{equation}\label{eq:formdiff}
		0\le\E(f,f)-\E_\rho(f,f)\le C\rho^{-\beta}\norm f_2^2 .
	\end{equation}
The difference in \eqref{eq:formdiff} extends to a bounded quadratic form on $L^2$ with the same bound.
\end{proposition}
\begin{proof}
	By \eqref{eq:jupper} and \eqref{eq:vd},  we have on the annulus $2^k\rho\le d(x,y)<2^{k+1}\rho$,
	\[
	\int_{2^k\rho\le d(x,y)<2^{k+1}\rho}J(x,y)\,d\mu(y)
	\le\frac{C\,V(x,2^{k+1}\rho)}{V(x,2^k\rho)\,(2^k\rho)^\beta}
	\le C2^{-k\beta}\rho^{-\beta}.
	\]
	Summing over $k\ge0$ gives
	\[
	\int_{B(x,\rho)^c}J(x,y)\,d\mu(y)
	\le C\rho^{-\beta}\sum_{k\ge0}2^{-k\beta}
	=\frac{C}{1-2^{-\beta}}\,\rho^{-\beta}.
	\]
For $f\in\F$ the difference in \eqref{eq:formdiff} equals
\[
\frac12\iint_{d(x,y)\ge\rho}(f(x)-f(y))^2J(x,y)\,d\mu(y)\,d\mu(x).
\]
This integral also defines the extension to $L^2$, by the following bound.
	Next, using $(f(x)-f(y))^2\le2f(x)^2+2f(y)^2$ and symmetry, we have
	\[
	\E(f,f)-\E_\rho(f,f)\leq 2\int_M f(x)^2\int_{d(x,y)\ge\rho}J(x,y)\,d\mu(y)\,d\mu(x)\le C\rho^{-\beta}\norm f_2^2. \qedhere
	\]
\end{proof}

By Proposition \ref{prop:tail} and the averaging argument of \cite[Proposition 2.1]{HL}, we prove the self-improvement property of ($\mathrm{CIB}$).

\begin{proposition}(\cite[Proposition 2.1]{HL})\label{prop:selfimprove}
Assume ($\mathrm{CIB}$), \eqref{eq:vd} and $(J_{\le})$. For every pair $B(x_0,R)\Subset B(x_0,R+r)$ and every integer $N\ge1$ there is a cutoff $\phi_N$, independent of $u$, such that
\begin{align}\label{eq:average}
\int_M u^2\,d\Gamma(\phi_N)\le\frac{4C_1}{N}\E(u,u)+CN^{\beta}r^{-\beta}\norm u_2^2
\end{align}
for all $u\in\F\cap L^\infty$, and
\begin{align}\label{eq:average2}
	\norm{\phi_N-\Psi}_\infty\le N^{-1},
\end{align}
where $\Psi(z)=((R+r-d(x_0,z))/r)_+\wedge1$ and $C$ depends only on $C_2$ and the constant in \eqref{eq:tailJ}.
\end{proposition}
\begin{proof}
Assuming \eqref{eq:vd} and $(J_{\le})$, we have \eqref{eq:tailJ}, that is,
\cite[(2.23)]{HL} still holds. We follow the proof of
\cite[Proposition 2.1]{HL} line by line to obtain the desired assertion. Hence, we omit
the details here.
\end{proof}
%

\subsection{The anchored Nash inequality}\label{sec:anchored}

\begin{lemma}\label{lem:super}
	Assume ($\mathrm{DUE}$). Then for every $t>0$ and every $f\in\F\cap L^1(M,\mu)$, we
	have
	\begin{equation}\label{eq:super}
		\norm f_2^2\le t\E(f,f)+C\left(\int_M \frac{|f(z)|}{\sqrt{V(z,t^{1/\beta})}} d\mu(z)\right)^2 .
	\end{equation}
\end{lemma}
\begin{proof}
	By \cite[Section 1.3]{FOT}, there exists a spectral family $\{E_{\lambda}: \lambda\in [0,\infty) \}$ such that
	\begin{align*}
		\E(f,f)=\int_{0}^{\infty} \lambda d (E_{\lambda}f,f), \quad P_t=\int_{0}^{\infty} e^{-\lambda t} dE_{\lambda}.
	\end{align*}
	Then the spectral inequality $1-e^{-\lambda t}\le \lambda t$ for $\lambda\ge0$ gives
	\begin{align}
		(f-P_tf,f)=\int_0^\infty(1-e^{-\lambda t})\,d (E_{\lambda}f,f) \le t\int_0^\infty\lambda\,d (E_{\lambda}f,f)=t\E(f,f).\label{eq3.1.1}
	\end{align}

	For the other term,  we use the positivity of $P_t$ and the symmetry of heat kernel $p_t$,
	\begin{align}
		(P_tf,f) \leq (P_t|f|,|f|)
		=\int_M\int_M |f(x)|\,p_t(x,z)\,|f(z)|\,d\mu(z)\,d\mu(x).\label{eq3.1.2}
	\end{align}
	By \eqref{eq:twodue} and ($\mathrm{DUE}$) at both $x$ and $z$, we have
	\[
	p_t(x,z)\le\sqrt{p_t(x,x)p_t(z,z)}\le\frac{C}{\sqrt{V(x,t^{1/\beta})V(z,t^{1/\beta})}} .
	\]
	Inserting this bound to \eqref{eq3.1.2}, we obtain
	\begin{align}
		(P_tf,f)\le C\left(\int_M\frac{|f(z)|}{\sqrt{V(z,t^{1/\beta})}}\,d\mu(z)\right)^2 .\label{eq3.1.3}
	\end{align}
	Adding \eqref{eq3.1.1} and \eqref{eq3.1.3} gives \eqref{eq:super}.
\end{proof}

Fix $x_0\in M$, $R>0$. Put $S_k=2^kR$ and let $\ell_k(z)=((2S_k-d(x_0,z))/S_k)_+\wedge1$
be the radial profile for the pair $B(x_0,S_k)\Subset B(x_0,2S_k)$. We do not require $\ell_k\in\F$.
 Assume ($\mathrm{CIB}$) and $(J_{\le})$. Fix $0<\delta<1$. For $A\geq 1$, apply Proposition~\ref{prop:selfimprove} with
 $$n_{k,A}=\lceil A2^{\delta k}\rceil,$$
 and denote the resulting cutoff by $\phi_{k,A}$.
Fix $a_0>0$ sufficiently large depending on $\alpha$ and set formally
\begin{equation}\label{eq:logweight}
	L_A:=a_0\sum_{k\ge0}(1-\phi_{k,A}),
	\qquad
	L:=a_0\sum_{k\ge0}(1-\ell_k).
\end{equation}
For fixed $A$, on the union of the exceptional sets of the cutoffs we set $\phi_{k,A}=\ell_k$ for all $k$. Thus the cutoff conditions and the approximation bounds hold pointwise, and both sums are locally finite.

\begin{lemma}\label{lem:log}
For every fixed $A\ge1$ and every $u\in\F\cap L^\infty$, the weights in \eqref{eq:logweight} satisfy
\begin{align}
&\norm{L_A-L}_\infty\le C/A, \label{eq:Lapprox}\\
&e^{L(z)}\ge c\left(1+\frac{d(x_0,z)}{R}\right)^{\alpha/2}, \label{eq:Lgrowth}\\
&\int_M u^2\,d\Gamma(L_A)\le CA^{-1}\E(u,u)+CA^{\beta}R^{-\beta}\norm u_2^2, \label{eq:Lenergy}\\
&|L_A(z)-L_A(w)|\le C\frac{d(z,w)}{R}+C/A . \label{eq:Losc}
\end{align}
\end{lemma}
\begin{proof}
We prove the four claims separately. Throughout we use
\begin{equation}\label{eq:nrange}
A2^{\delta k}\le n_{k,A}=\lceil A2^{\delta k}\rceil\le 2A2^{\delta k}\qquad(k\ge0).
\end{equation}

\emph{(i)} By Proposition~\ref{prop:selfimprove} applied to the pair $B(x_0,S_k)\Subset B(x_0,2S_k)$ with $N=n_{k,A}$ layers, the cutoff $\phi_{k,A}$ satisfies $\norm{\phi_{k,A}-\ell_k}_\infty\le n_{k,A}^{-1}$. Hence, by the triangle inequality for the supremum norm and \eqref{eq:nrange},
\[
\norm{L_A-L}_\infty
\le a_0\sum_{k\ge0}\norm{\phi_{k,A}-\ell_k}_\infty
\le a_0\sum_{k\ge0}n_{k,A}^{-1}
\le\frac{a_0}{A}\sum_{k\ge0}2^{-\delta k}
=\frac{a_0}{A}\cdot\frac1{1-2^{-\delta}} .
\]
The geometric series converges because $\delta>0$. This proves \eqref{eq:Lapprox}.

\emph{(ii).} Let $d(x_0,z)\ge2R$ and put $K=\lfloor\log_2(d(x_0,z)/R)\rfloor-1\ge0$. For every $0\le k\le K$ we have $2S_k=2^{k+1}R\le2^{K+1}R\le d(x_0,z)$, so $z\notin B(x_0,2S_k)$ and therefore $\ell_k(z)=0$, that is, $1-\ell_k(z)=1$. All the remaining terms are non-negative, so
\[
L(z)=a_0\sum_{k\ge0}(1-\ell_k(z))\ge a_0(K+1)\ge a_0\big(\log_2(d(x_0,z)/R)-1\big),
\]
where we used $K+1\ge\log_2(d(x_0,z)/R)-1$. Taking exponentials,
\[
e^{L(z)}\ge e^{-a_0}\Big(\frac{d(x_0,z)}{R}\Big)^{a_0/\ln2},
\]
so \eqref{eq:Lgrowth} for $d(x_0,z)\ge2R$ holds as soon as $a_0/\ln2\ge \alpha/2$, that is, $a_0\ge \alpha\ln2/2$; we fix from now on such an $a_0$ once and for all. For $d(x_0,z)\le2R$ the bound follows from $L\ge0$, which gives $e^L\ge1\ge 3^{-\alpha/2}(1+d(x_0,z)/R)^{\alpha/2}$.

\emph{(iii).} By the Cauchy-Schwarz inequality for energy measures, for any finite family $f_1,\dots,f_n\in\F\cap L^\infty$,
\[
\Big(\int_M u^2\,d\Gamma\Big(\sum_{k=1}^nf_k\Big)\Big)^{1/2}
\le\sum_{k=1}^n\Big(\int_M u^2\,d\Gamma(f_k)\Big)^{1/2}.
\]
Apply this inequality to $-a_0\sum_{k=0}^N\phi_{k,A}$, which differs from $L_{A,N}:=a_0\sum_{k=0}^N(1-\phi_{k,A})$ by a constant. On each bounded ball the sums $L_{A,N}$ eventually agree with $L_A$ on a neighbourhood of the ball. By strong locality their local energy measures there stabilize, defining $\Gamma^{(L)}(L_A)$. Exhausting $M$ by such balls gives the lower limit bound for the local integrals. For the jump integrals use Fatou's lemma in \eqref{eq:gamma}. Thus
\begin{equation}\label{eq:Lenergycs}
\Big(\int_M u^2\,d\Gamma(L_A)\Big)^{1/2}
\le a_0\sum_{k\ge0}\Big(\int_M u^2\,d\Gamma(\phi_{k,A})\Big)^{1/2}.
\end{equation}
By Proposition~\ref{prop:selfimprove} applied with shell width $S_k$ (so that $r^{-\beta}=S_k^{-\beta}$ in \eqref{eq:average}), and with $N=n_{k,A}$,
\[
\int_M u^2\,d\Gamma(\phi_{k,A})\le\frac{4C_1}{n_{k,A}}\E(u,u)+Cn_{k,A}^{\beta}S_k^{-\beta}\norm u_2^2 .
\]
Taking square roots and using $\sqrt{x+y}\le\sqrt x+\sqrt y$,
\[
\Big(\int_M u^2\,d\Gamma(\phi_{k,A})\Big)^{1/2}
\le Cn_{k,A}^{-1/2}\E(u,u)^{1/2}+Cn_{k,A}^{\beta/2}S_k^{-\beta/2}\norm u_2 .
\]
We now sum the two terms separately, using \eqref{eq:nrange} and $S_k=2^kR$:
\[
\sum_{k\ge0}n_{k,A}^{-1/2}\le A^{-1/2}\sum_{k\ge0}2^{-\delta k/2}
=\frac{A^{-1/2}}{1-2^{-\delta/2}},
\]
which converges because $\delta>0$, and
\[
\sum_{k\ge0}n_{k,A}^{\beta/2}S_k^{-\beta/2}
\le(2A)^{\beta/2}R^{-\beta/2}\sum_{k\ge0}2^{k\beta(\delta-1)/2}
=\frac{C A^{\beta/2}R^{-\beta/2}}{1-2^{\beta(\delta-1)/2}},
\]
which converges because $\delta<1$.  Substituting the two series into \eqref{eq:Lenergycs} gives
\[
\Big(\int_M u^2\,d\Gamma(L_A)\Big)^{1/2}
\le CA^{-1/2}\E(u,u)^{1/2}+CA^{\beta/2}R^{-\beta/2}\norm u_2,
\]
and squaring with $(x+y)^2\le2x^2+2y^2$ gives \eqref{eq:Lenergy}.

\emph{(iv).} The function $\ell_k$ is Lipschitz with constant $S_k^{-1}$, so
\[
|L(z)-L(w)|\le a_0\sum_{k\ge0}\frac{d(z,w)}{S_k}
=\frac{2a_0\,d(z,w)}{R},
\]
because $\sum_k2^{-k}=2$. On the other hand $\norm{L_A-L}_\infty\le C/A$ by \eqref{eq:Lapprox}. Writing
\[
L_A(z)-L_A(w)=\big(L_A(z)-L(z)\big)+\big(L(z)-L(w)\big)+\big(L(w)-L_A(w)\big)
\]
and bounding the first and the third term by $C/A$, we obtain \eqref{eq:Losc}.
\end{proof}

\begin{remark}[Unbounded weights]\label{rem:unbounded}
	Both $L$ and $L_A$ grow like $a_0\log_2(d(x_0,\cdot)/R)$ at large distances and need not belong to $\F$. The bounded sums $L_{A,N}=a_0\sum_{k=0}^N(1-\phi_{k,A})$ belong to $\F'=\{f+a:f\in \F,\text{ } a\in \mathbb{R}\}$. No such assertion is needed for $L_N:=a_0\sum_{k=0}^N(1-\ell_k)$. The proof gives \eqref{eq:Lapprox}, \eqref{eq:Lenergy} and \eqref{eq:Losc} for $L_{A,N},L_N$ uniformly in $N$. We use \eqref{eq:Lgrowth} for $L$ itself. Additive constants cancel in $\Gamma$ and in the conjugation $e^{\psi+c}Q_te^{-(\psi+c)}=e^{\psi}Q_te^{-\psi}$.
\end{remark}

For $0<T\le R^\beta$ set
\begin{equation}\label{eq:Vcal}
s=T^{1/\beta},\qquad
\mathcal V_{x_0,R,T}=V(x_0,R)\Big(\frac{s}{R}\Big)^{\alpha},\qquad
\nu=\frac{\beta}{\alpha}.
\end{equation}
The quantity $\mathcal V_{x_0,R,T}$ is the effective volume at scale $s$. If $V(x,r)\asymp r^\alpha$ with the same exponent $\alpha$ as in \eqref{eq:Vcal}, then $\mathcal V_{x_0,R,T}\asymp V(x_0,s)$.

\begin{proposition}[Anchored Nash inequality]\label{prop:nash}
Assume ($\mathrm{DUE}$), ($\mathrm{CIB}$) and $(J_{\le})$. Then for every $h\in\F$ and every $0<T\le R^\beta$,
\begin{equation}\label{eq:anchorednash}
\norm h_2^{2+2\nu}\le
C\,T\,\mathcal V_{x_0,R,T}^{-\nu}\left(\E(h,h)+T^{-1}\norm h_2^2\right)
\left(\int_M |h|\,e^{L}\,d\mu\right)^{2\nu}.
\end{equation}
\end{proposition}
\begin{proof}
The cases $h=0$ and $\int_M|h|e^L\,d\mu=\infty$ are immediate. Otherwise $h\in L^1$ since $e^L\ge1$, and we put $q=\norm h_2^2>0$.
Let $0<r\le s=T^{1/\beta}$. By \eqref{eq:volcompare} and \eqref{eq:Lgrowth}, we have
\begin{equation}\label{eq:weightcompare}
V(z,r)^{-1/2}
\le C\,V(x_0,R)^{-1/2}\Big(\frac{R+d(x_0,z)}{r}\Big)^{\alpha/2}\le C\,V(x_0,R)^{-1/2}\Big(\frac{R}{r}\Big)^{\alpha/2}e^{L(z)} .
\end{equation}

Taking $t=r^{\beta}$ in Lemma~\ref{lem:super} yields
\[
\norm h_2^2\le r^\beta\E(h,h)+C\left(\int_M|h(z)|V(z,r)^{-1/2}\,d\mu(z)\right)^2 .
\]
By \eqref{eq:weightcompare}, and writing $I=\int_M|h|e^{L}\,d\mu$,
\begin{equation}\label{eq:superweighted}
\norm h_2^2\le r^\beta\E(h,h)+C\,V(x_0,R)^{-1}\Big(\frac{R}{r}\Big)^{\alpha}I^2 .
\end{equation}

Let
$H=\E(h,h)+T^{-1}\norm h_2^2$ and choose
\begin{align}
r^\beta=\frac{\norm h_2^2}{2H}\le \frac{T}{2}
\end{align}
and $r^\beta\E(h,h)\le\frac {\norm h_2^2}{2}$, so the first term of \eqref{eq:superweighted} is at most $\frac{\norm h_2^2}{2}$. Hence
\[
\frac{\norm h_2^2}{2}\le C\,V(x_0,R)^{-1}\Big(\frac{R}{r}\Big)^{\alpha}I^2
=C\,V(x_0,R)^{-1}R^{\alpha}\Big(\frac{2H}{q}\Big)^{\alpha/\beta}I^2,
\]
that is,
\begin{equation}\label{eq:qpower}
\norm h_2^{2(1+\alpha/\beta)}\le C\,V(x_0,R)^{-1}R^{\alpha}H^{\alpha/\beta}I^2 .
\end{equation}
Raising \eqref{eq:qpower} to the power $\beta/\alpha=\nu$ gives
\begin{equation}\label{eq:qnu}
\norm h_2^{2(1+\nu)}\le C\,V(x_0,R)^{-\nu}R^{\beta}H I^{2\nu}.
\end{equation}
By the definition of $\mathcal V_{x_0,R,T}$ and $s$,
\[
\mathcal V_{x_0,R,T}^{\nu}=V(x_0,R)^{\nu}\Big(\frac{s}{R}\Big)^{\alpha\nu}
=V(x_0,R)^{\nu}\Big(\frac{s}{R}\Big)^{\beta}
=V(x_0,R)^{\nu}\frac{s^\beta}{R^\beta}
=V(x_0,R)^{\nu}\frac{T}{R^\beta},
\]
because $s^\beta=T$. Hence $V(x_0,R)^{-\nu}R^\beta=T\mathcal V^{-\nu}$, and \eqref{eq:qnu} becomes
\[
\norm h_2^{2(1+\nu)}\le C\,T\,\mathcal V_{x_0,R,T}^{-\nu}H I^{2\nu},
\]
which is \eqref{eq:anchorednash}.

Only the growth bound \eqref{eq:Lgrowth} on $L$ is needed here.
\end{proof}

\section{The Davies estimate}\label{sec:davies}

Throughout this section we assume ($\mathrm{DUE}$), ($\mathrm{CIB}$) and $(J_{\le})$. The constants $c,C$ in the statements of the lemmas and propositions of this section depend only on $\alpha,\beta$, the constants in (VD), (DUE), (CIB) and $(J_{\le})$, and the fixed choices of $\delta$ and $a_0$ in Section~\ref{sec:anchored}. We first fix a centre $a\in M$ and a scale $R>0$ for the weights. We also fix $0<\rho\le cR$ and $\lambda\ge1$. In this section we prove the off-diagonal estimate for the truncated semigroup $Q_t$, that is, Proposition~\ref{prop:Davies}.

(The kernel $q_t$ exists. Indeed, let $H$ be the integral operator with kernel $J(z,w)\one_{\{d(z,w)\ge\rho\}}$ and put $k_\rho(z)=\int_{d(z,w)\ge\rho}J(z,w)\,d\mu(w)$. By \eqref{eq:tailJ}, $k_\rho\le b=C\rho^{-\beta}$, and $H$ is bounded on $L^2$ by symmetry and Lemma~\ref{lem:schur}. Thus $B=H+(b-k_\rho)I$ preserves positivity and $\mathcal L-bI=L_\rho-B$, where $L_\rho$ is the non-negative generator of $Q_t$. Duhamel's formula gives
\[
e^{bt}P_t=Q_t+\int_0^t Q_s B e^{b(t-s)}P_{t-s}\,d s\ge Q_t
\]
on non-negative functions.

For joint measurability, take refining countable Borel partitions into sets of finite measure generating the Borel $\sigma$-field, ignoring null cells. On each rectangle $U\times W$ of the $n$-th partition put
\[
q_t^{(n)}(z,w)=\frac{(\one_U,Q_t\one_W)}{\mu(U)\mu(W)}.
\]
These functions are measurable in $(t,z,w)$ by strong continuity. For fixed $t$, on each initial rectangle they form a non-negative martingale dominated by the cell averages of the integrable function $e^{bt}p_t$. These averages are the conditional expectations of a single integrable function and hence are uniformly integrable. Thus $q_t^{(n)}$ converges almost everywhere and in $L^1$ on each initial rectangle, and its limit is dominated by $e^{bt}p_t$ since the partitions generate the product $\sigma$-field. Taking the limit wherever finite and zero otherwise gives a jointly measurable $q_t$. Its integrals on the partition rectangles agree with the corresponding pairings of $Q_t$. By density and $q_t\le e^{bt}p_t$, it represents $Q_t$ on $L^2$.)

Let $\psi\in\F\cap L^\infty$. For $f\in L^2$ we set $T^\psi_tf=e^{\psi}Q_t(e^{-\psi}f)$; since $\psi$ is bounded, $T^\psi_t$ is a bounded operator on $L^2$, and its kernel is $e^{\psi(x)-\psi(y)}q_t(x,y)$. We write $\osc(\psi,\rho)$ for the essential supremum with respect to $\mu\times\mu$ of $|\psi(z)-\psi(w)|$ over pairs with $d(z,w)\le\rho$.

\subsection{The level-dependent weights}\label{sec:parameters}

\begin{lemma}(\cite[Lemma 3.1]{HL})\label{lem:algebra}
Let $p\ge1$, let $F\in\F\cap L^\infty$ be non-negative, and let $\psi\in\F\cap L^\infty$. Then
\begin{equation}\label{eq:daviesalgebra}
\E_\rho(e^{-\psi}F,e^{\psi}F^{2p-1})\ge
\frac{1}{2p}\E_\rho(F^p,F^p)
-Cp\,e^{2\osc(\psi,\rho)}\int_M F^{2p}\,d\Gamma_\rho(\psi).
\end{equation}
If the form is strongly local, the factor $e^{2\osc(\psi,\rho)}$ may be replaced by $1$.
\end{lemma}

 Let $\Psi(z)=((R/2-d(a,z))/(R/4))_+\wedge1$, and put
\begin{equation}\label{eq:Lambda}
\Lambda=e^{C_{*}\lambda\rho/R},
\end{equation}
where the constant $C_{*}$ is  a large constant to be fixed. We choose the parameters
\begin{equation}\label{eq:parameters}
A_p=C_0p^2\Lambda,\qquad N_p=\lceil C_0p^2(1+\lambda)^2\Lambda\rceil ,
\end{equation}
where $C_0$ is a large constant to be fixed.  
	Let $\phi_p$ be a cutoff function for the pair of balls
	$B(a,R/4)\Subset B(a,R/2)$ given by
	Proposition~\ref{prop:selfimprove} with $N=N_p$.
	Let $L_p$ be the logarithmic weight defined by
	\eqref{eq:logweight} with $x_0=a$ and $A=A_p$.
We define
\begin{equation}\label{eq:orbits}
u_{p,t}=e^{\lambda\phi_p}Q_t(e^{-\lambda\phi_p}f),\qquad
G_{p,t}=e^{-(1-1/p)L_p}u_{p,t},
\qquad
\psi_p=\lambda\phi_p-(1-\tfrac1p)L_p.
\end{equation}
Here $p\ge1$ and initially $f\in L^2$ is bounded and non-negative. 
	Note that all the estimates below remain valid if
	$\lambda\phi_p$ is replaced by $-\lambda\phi_p$
	in \eqref{eq:orbits}. In either case, we take
	$\lambda\ge1$ and choose $A_p$ and $N_p$ as in
	\eqref{eq:parameters}.
 The phase estimates and the iteration hold for either fixed choice of sign, since the bounds use absolute differences and squares. Let $Y_p$ be defined for $p\ge1$ and $Z_p$ for $p\ge2$ by
\begin{align}
Y_p(t)&=\norm{G_{p,t}}_{2p}^{2p}=\int_M u_{p,t}^{2p} e^{-(2p-2)L_p}d\mu.\label{eq:Yp}\\
Z_p(t)&=\norm{G_{p/2,t}}_{p}=\left(\int_M u_{p/2,t}^p\,e^{-(p-2)L_{p/2}}\,d\mu\right)^{1/p} .\label{eq:Zp}
\end{align}
Hence
\begin{equation}\label{eq:Zidentity}
Z_{2p}(t)=\norm{G_{p,t}}_{2p}=Y_p(t)^{1/(2p)},
\end{equation}

\begin{lemma}\label{lem:Yderivative}
There are constants $c,C>0$ such that for every $p\ge1$, every bounded non-negative $f\in L^2$ and every $t>0$,
\begin{equation}\label{eq:Yderivative}
Y_p'(t)=-2p\,\E_\rho\big(e^{-\psi_p}G_{p,t},\,e^{\psi_p}G_{p,t}^{2p-1}\big),
\end{equation}
and
\begin{equation}\label{eq:absorbed}
\E_\rho\big(e^{-\psi_p}G_{p,t},e^{\psi_p}G_{p,t}^{2p-1}\big)
\ge\frac{c}{p}\E(G_{p,t}^p,G_{p,t}^p)-Cp^{2\beta+1}K\norm{G_{p,t}}_{2p}^{2p},
\end{equation}
where
\begin{equation}\label{eq:K}
K=\rho^{-\beta}+R^{-\beta}(1+\lambda)^{2\beta+2} e^{(\beta+1)C_{*}\lambda\rho/R}.
\end{equation}
\end{lemma}
\begin{proof}
Put $v_t=Q_t(e^{-\lambda\phi_p}f)$ and $w=e^{\psi_p}$, so $G_{p,t}=w v_t$. Write $\psi_{p,N}$ for the phase with $L_p$ replaced by $L_{A_p,N}$ of Remark~\ref{rem:unbounded}, and set $w_N=e^{\psi_{p,N}}$. Then $w_N\le e^\lambda$ and $w_N\to w$ almost everywhere. For $h\in\F\cap L^\infty$, $w_N h\in\F$ since $\psi_{p,N}$ belongs to $\F\cap L^\infty$ up to a constant. The local product rule and the jump difference estimate give
\[
\E(w_N h,w_N h)\le 2e^{2\lambda}\left(\E(h,h)+\int_M h^2\,d\Gamma(\psi_{p,N})\right).
\]
The right-hand side is bounded uniformly in $N$ by \eqref{eq:average} and the finite-sum version of \eqref{eq:Lenergy}. Thus $w h\in\F$ by $L^2$ convergence and lower semicontinuity.

For $t>0$, $v_t\in D(L_\rho)\cap L^\infty$ by spectral calculus and sub-Markovianity. Consequently $G_{p,t}$, $G_{p,t}^p$ and $w G_{p,t}^{2p-1}$ belong to $\F$. The orbit is differentiable in $L^2$ and uniformly bounded in $L^\infty$. For the power $2p$, the integrated Taylor remainder is $O(\norm{G_{p,t+s}-G_{p,t}}_2^2)=O(s^2)$.
Since $G_{p,t}=e^{\psi_p}Q_t(e^{-\lambda\phi_p}f)$ and $Q_t=e^{-tL_\rho}$, where $L_\rho$ is the generator of $\E_\rho$, we have $\partial_tG_{p,t}=-e^{\psi_p}L_\rho(e^{-\psi_p}G_{p,t})$. Hence
\begin{equation*}
\begin{aligned}
Y_p'(t)&=2p\int_M G_{p,t}^{2p-1}\partial_tG_{p,t}\,d\mu
=-2p\int_M G_{p,t}^{2p-1}e^{\psi_p}L_\rho(e^{-\psi_p}G_{p,t})\,d\mu\\
&=-2p\,\E_\rho\big(e^{-\psi_p}G_{p,t},e^{\psi_p}G_{p,t}^{2p-1}\big),
\end{aligned}
\end{equation*}
which is \eqref{eq:Yderivative}. The derivative is continuous for $t>0$, since $L_\rho v_t$ is continuous in $L^2$ by spectral calculus and $G_{p,t}^{2p-1}$ is continuous in $L^2$ by the uniform $L^\infty$ bound. To prove \eqref{eq:absorbed}, we first derive an estimate independent of $N$ and then let $N\to\infty$.
For simplicity, we write $L_p$, $\psi_p$ and $G_{p,t}$ for $L_{A_p,N}$, $\psi_{p,N}$ and $w_Nv_t$, respectively.
Since $L_p-a_0(N+1)\in\F\cap L^\infty$, we have
\[
    \psi_p+c_N\in\F\cap L^\infty,
    \qquad c_N=\left(1-\frac1p\right)a_0(N+1).
\]
Thus we may apply Lemma~\ref{lem:algebra} to $\psi_p+c_N$.
By bilinearity, the factors $e^{-c_N}$ and $e^{c_N}$ cancel on the left-hand side of \eqref{eq:daviesalgebra}.
The right-hand side is also unchanged, since adding a constant to $\psi_p$ affects neither $\Gamma_\rho(\psi_p)$ nor $\osc(\psi_p,\rho)$.

By Lemma~\ref{lem:algebra} with $\psi=\psi_p$ and $F=G_{p,t}$,
\begin{equation}\label{eq:algapplied}
\E_\rho\big(e^{-\psi_p}G_{p,t},e^{\psi_p}G_{p,t}^{2p-1}\big)
\ge\frac{1}{2p}\E_\rho(G_{p,t}^p,G_{p,t}^p)
-Cp\,e^{2\osc(\psi_p,\rho)}\int_M G_{p,t}^{2p}\,d\Gamma_\rho(\psi_p),
\end{equation}
and it remains to estimate the last integral and the oscillation. Since $\psi_p=\lambda\phi_p-(1-\frac1p)L_p$, the Cauchy-Schwarz inequality for energy measures gives
\[
\int_M G_{p,t}^{2p}\,d\Gamma_\rho(\psi_p)
\le2\lambda^2\int_M G_{p,t}^{2p}\,d\Gamma(\phi_p)+2\int_M G_{p,t}^{2p}\,d\Gamma(L_p),
\]
where we used that $\Gamma_\rho\le\Gamma$ and $(a+b)^2\le2a^2+2b^2$. By Proposition~\ref{prop:selfimprove} applied with $N_p$ layers (and shell width $R/4$, so that $r^{-\beta}=4^\beta R^{-\beta}$) and by \eqref{eq:Lenergy},
\begin{equation}\label{eq:phaseenergy}
\int_M G_{p,t}^{2p}\,d\Gamma(\phi_p)\le\frac{4C_1}{N_p}\E(G_{p,t}^p,G_{p,t}^p)+CN_p^\beta R^{-\beta}\norm{G_{p,t}}_{2p}^{2p},
\end{equation}
\begin{equation}\label{eq:phaseenergylog}
\int_M G_{p,t}^{2p}\,d\Gamma(L_p)\le CA_p^{-1}\E(G_{p,t}^p,G_{p,t}^p)+CA_p^\beta R^{-\beta}\norm{G_{p,t}}_{2p}^{2p}.
\end{equation}
Hence
\begin{equation}\label{eq:phasebound}
\int_M G_{p,t}^{2p}\,d\Gamma_\rho(\psi_p)
\le C\left(\frac{\lambda^2}{N_p}+\frac{1}{A_p}\right)\E(G_{p,t}^p,G_{p,t}^p)
+CR^{-\beta}\left(\lambda^2N_p^\beta+A_p^\beta\right)\norm{G_{p,t}}_{2p}^{2p}.
\end{equation}

The profile $\Psi$ is Lipschitz with constant $4/R$, $\phi_p$ approximates $\Psi$ within $1/N_p$, and $L_p$ satisfies \eqref{eq:Losc}. Hence, for almost every pair with $d(z,w)\le\rho$,
\begin{align*}
|\psi_p(z)-\psi_p(w)|&\leq\lambda|\phi_p(z)-\phi_p(w)|+(1-\frac1p)|L_p(z)-L_p(w)|\nonumber\\
&\leq \lambda\left(|\Psi(z)-\Psi(w)|+\frac{2}{N_p}\right)+C\frac{d(z,w)}{R}+\frac{C}{A_p}\nonumber\\
&\le4\lambda\frac{\rho}{R}+\frac{2\lambda}{N_p}+C\frac{\rho}{R}+\frac{C}{A_p}
\le C\lambda\frac{\rho}{R}+\frac{C}{A_p},
\end{align*}
because $\lambda\ge1$ and $N_p\ge A_p(1+\lambda)^2$. Therefore
$$e^{2\osc(\psi_p,\rho)}\le e^{C\lambda\rho/R}e^{C/A_p}\le C\Lambda,$$ by taking $C_*$ sufficiently large and using $A_p\ge1$.

Using \eqref{eq:parameters}, we estimate the energy coefficient of \eqref{eq:phasebound} as follows
\begin{align}
Cp\,e^{2\osc(\psi_p,\rho)}\left(\frac{\lambda^2}{N_p}+\frac{1}{A_p}\right)
&\le Cp\Lambda\left(\frac{\lambda^2}{C_0p^2(1+\lambda)^2\Lambda}+
\frac{1}{C_0p^2\Lambda}\right)\nonumber\\
&\le Cp\Lambda\cdot\frac{2}{C_0p^2\Lambda}
\le\frac1{4p},\label{energycoef}
\end{align}
provided $C_0\ge8C$.

For the $L^{2p}$ coefficient, again by \eqref{eq:parameters} and the oscillation bound,
\begin{align}
&Cp\,e^{2\osc(\psi_p,\rho)}R^{-\beta}\left(\lambda^2N_p^\beta+A_p^\beta\right)\nonumber\\
&\quad\le CR^{-\beta}p^{2\beta+1}\Lambda^{\beta+1}
\left(\lambda^2(1+\lambda)^{2\beta}+1\right)\nonumber\\
&\quad\le Cp^{2\beta+1}R^{-\beta}(1+\lambda)^{2\beta+2}\Lambda^{\beta+1},\label{L2coef}
\end{align}
because $N_p\le2C_0p^2(1+\lambda)^2\Lambda$ and $\lambda^2(1+\lambda)^{2\beta}\le(1+\lambda)^{2\beta+2}$.
Multiplying \eqref{eq:phasebound} by $Cp\,e^{2\osc(\psi_p,\rho)}$ and using \eqref{energycoef} and \eqref{L2coef}, we have
\begin{align}
Cp\,e^{2\osc(\psi_p,\rho)}\int_MG_{p,t}^{2p}\,d\Gamma_\rho(\psi_p)
\le\frac{1}{4p}\E(G_{p,t}^p,G_{p,t}^p)
+Cp^{2\beta+1}R^{-\beta}(1+\lambda)^{2\beta+2} \Lambda^{\beta+1} \norm{G_{p,t}}_{2p}^{2p}.\label{eq:phasebound2}
\end{align}

 Substituting \eqref{eq:phasebound2}  into \eqref{eq:algapplied}, and replacing $\E_\rho$ by $\E$ with the help of
\[
0\le\E(G_{p,t}^p,G_{p,t}^p)-\E_\rho(G_{p,t}^p,G_{p,t}^p)\le C\rho^{-\beta}\norm{G_{p,t}}_{2p}^{2p},
\]
which is \eqref{eq:formdiff} applied to $G_{p,t}^p$, we obtain
\[
\E_\rho\big(e^{-\psi_p}G_{p,t},e^{\psi_p}G_{p,t}^{2p-1}\big)
\ge\frac{1}{4p}\E(G_{p,t}^p,G_{p,t}^p)-Cp^{2\beta+1}K\norm{G_{p,t}}_{2p}^{2p},
\]
uniformly in $N$. Restoring the original notation, the left-hand side is $(L_\rho v_t,w_N^{2p}v_t^{2p-1})$, which converges to $(L_\rho v_t,w^{2p}v_t^{2p-1})$ by dominated convergence. Since $(w_N v_t)^p\to G_{p,t}^p$ in $L^2$, lower semicontinuity of $\E$ gives \eqref{eq:absorbed} with $c=\frac14$.
\end{proof}
When $j=0$, Lemma~\ref{lem:algebra} allows us to replace the oscillation factor by $1$, and $\E_\rho=\E$. Thus we may take $\Lambda=1$ in \eqref{eq:parameters} and $K=R^{-\beta}(1+\lambda)^{2\beta+2}$ throughout, with $Q_t=P_t$ and no restriction involving $\rho$.

\subsection{The iteration in \texorpdfstring{$L^p$}{L\string^p}}\label{sec:iteration}

At level $p$ and at level $p/2$ the weights $\phi_p$ and $\phi_{p/2}$ are different, so the corresponding orbits cannot be compared directly. The next two lemmas show that they are comparable with a constant close to one, and that the weighted mass at level $p$ is controlled by the mass at level $p/2$.

\begin{lemma}\label{lem:orbits}
For $p=2,4,8,\dots$ and each fixed $t\ge0$, we have $\mu$-almost everywhere
\begin{equation}\label{eq:orbitcompare}
e^{-2\delta_p}u_{p/2,t}\le u_{p,t}\le e^{2\delta_p}u_{p/2,t},
\end{equation}
where
$$
\delta_p=\norm{\lambda\phi_p-\lambda\phi_{p/2}}_\infty\le C/p^2 .
$$
\end{lemma}
\begin{proof}
Both $\phi_p$ and $\phi_{p/2}$ approximate the same function $\Psi$ within $1/N_{p}$ and $1/N_{p/2}$ respectively, so
\begin{align}
\delta_p=\norm{\lambda\phi_p-\lambda\phi_{p/2}}_\infty
\le\lambda\Big(\frac1{N_p}+\frac1{N_{p/2}}\Big)\le\frac{C\lambda}{C_0(p/2)^2(1+\lambda)^2\Lambda}\le\frac{C}{p^2},
\end{align}
where we use \eqref{eq:parameters} and $\lambda/(1+\lambda)^2\le1$.

Since $Q_t$ is positivity preserving, and since $e^{-\lambda\phi_{p/2}}f\le e^{\delta_p}e^{-\lambda\phi_p}f$ and $e^{-\lambda\phi_p}f\le e^{\delta_p}e^{-\lambda\phi_{p/2}}f$ $\mu$-almost everywhere, we get
\[
e^{-\delta_p}Q_t(e^{-\lambda\phi_{p/2}}f)\le Q_t(e^{-\lambda\phi_p}f)\le e^{\delta_p}Q_t(e^{-\lambda\phi_{p/2}}f).
\]
It remains to multiply by $e^{\lambda\phi_p}$ and to express the result through $u_{p/2,t}$. For the upper bound, multiplying by $e^{\lambda\phi_p}$ gives
\[
u_{p,t}=e^{\lambda\phi_p}Q_t(e^{-\lambda\phi_p}f)
\le e^{\delta_p}e^{\lambda\phi_p}Q_t(e^{-\lambda\phi_{p/2}}f)
=e^{\delta_p}e^{\lambda(\phi_p-\phi_{p/2})}u_{p/2,t}
\le e^{2\delta_p}u_{p/2,t},
\]
because $|\lambda\phi_p-\lambda\phi_{p/2}|\le\delta_p$. The lower bound is obtained in the same way from the other inequality, and the upper bound is $e^{4\delta_p}$ times the lower bound. This proves \eqref{eq:orbitcompare}.
\end{proof}

The next lemma is the only place where the half-level shift in the definition \eqref{eq:Zp} of $Z_p$ is used, it identifies the weighted mass of the Nash inequality with the mass at level $p/2$.

\begin{lemma}\label{lem:XZ}
For $p=2,4,\dots$ and all $t\ge0$,
\begin{equation}\label{eq:XZ}
\int_M u_{p,t}^p\,e^{-(p-1)L_p+L}\,d\mu\le C Z_p(t)^p.
\end{equation}

\end{lemma}
\begin{proof}
By \eqref{eq:orbitcompare}, $u_{p,t}^p\le e^{2p\delta_p}u_{p/2,t}^p$, and $e^{2p\delta_p}\le e^{C/p}\le C$. Hence it suffices to compare the exponential weights. Writing
\[
-(p-1)L_p+L=-(p-1)(L_p-L)+(p-2)(L_{p/2}-L)-(p-2)L_{p/2},
\]
which is an identity because the coefficients of $L$ add up to $(p-1)-(p-2)=1$, we get
\[
\int_M u_{p,t}^p\,e^{-(p-1)L_p+L}\,d\mu
\le e^{C}\int_M u_{p/2,t}^p\,e^{-(p-1)(L_p-L)+(p-2)(L_{p/2}-L)}\,e^{-(p-2)L_{p/2}}\,d\mu .
\]
By \eqref{eq:Lapprox} and \eqref{eq:parameters}, $\norm{L_p-L}_\infty\le C/A_p\le C/p^2$ and $\norm{L_{p/2}-L}_\infty\le C/A_{p/2}\le C/p^2$, so the exponent in the middle is at most
\[
(p-1)\frac{C}{p^2}+(p-2)\frac{C}{p^2}\le C
\]
uniformly in $p$ and $z$, and the integral is at most $e^{C}Z_p(t)^p$. This proves \eqref{eq:XZ}.
\end{proof}

The goal of this subsection is the following operator bound for the conjugated semigroup.

\begin{proposition}\label{prop:w2inf}
For $0<T\le R^\beta$, writing $x$ for the common centre of the weights, there is a constant $C$, independent of $x,R,T,\rho,\lambda$ and $f$, such that
\begin{equation}\label{eq:w2inf}
\norm{e^{-L}e^{\lambda\Psi}Q_T(e^{-\lambda\Psi}f)}_\infty
\le C\,\mathcal V_{x,R,T}^{-1/2}e^{CKT}\norm f_2
\end{equation}
for all $f\in L^2$, where $K$ is given by \eqref{eq:K}.
\end{proposition}

\begin{proof}
We first take a bounded non-negative $f\in L^2$, with $f\ne0$. By the spectral theorem $Q_t$ is injective, so $Y_p(t)>0$ and $Z_{2p}(t)>0$. For each fixed $p$ these quantities are bounded on $[0,T]$ by the $L^2$ and $L^\infty$ contractions of $Q_t$, since $0\le\phi_p\le1$ and $L_p\ge0$.
 At $p=1$ the factor $(1-1/p)$ vanishes, so $\psi_1=\lambda\phi_1$, $G_{1,t}=u_{1,t}$, and \eqref{eq:absorbed}  for $0<t\le T$ gives
\begin{equation}\label{eq:Y1}
	Y_1'(t)\le CK\,Y_1(t),\qquad\text{hence}\qquad Y_1(t)\le e^{CKT}Y_1(0)=e^{CKT}\|f\|_2^2 .
\end{equation}
Since $Y_1(t)^{1/2}=\|G_{1,t}\|_2=Z_2(t)$ by \eqref{eq:Zidentity} with $p=1$, and $W_2(T)=\sup_{t\le T}Z_2(t)$, we obtain
\begin{equation}\label{eq:W2}
	W_2(T)\le e^{CKT}\|f\|_2 .
\end{equation}

In what follows we take $p=2^j$ with $j=1,2,\ldots$.
 Recall that $Y_p(t)=\|G_{p,t}\|_{2p}^{2p}$ and let $h=G_{p,t}^p$. Then
\begin{equation}\label{eq:Yh}
\|h\|_2^2=\int_MG_{p,t}^{2p}\,d\mu=Y_p(t),
\qquad
\|he^L\|_1=\int_M u_{p,t}^p\,e^{-(p-1)L_p+L}\,d\mu\le CZ_p(t)^p,
\end{equation}
the last inequality being Lemma~\ref{lem:XZ}; note that this is precisely where the half-level shift in the definition \eqref{eq:Zp} of $Z_p$ is used. Applying Proposition~\ref{prop:nash} to this $h$, with the notation of \eqref{eq:Vcal},
\[
\E(h,h)+T^{-1}\|h\|_2^2
\ge c\,T^{-1}\mathcal V_{x,R,T}^{\nu}\|h\|_2^{2+2\nu}\|he^{L}\|_1^{-2\nu}
\ge c\,T^{-1}\mathcal V_{x,R,T}^{\nu}Y_p^{1+\nu}Z_p^{-2\nu p},
\]
so that
\begin{equation}\label{eq:nashG2}
\E(h,h)\ge c\,T^{-1}\mathcal V_{x,R,T}^{\nu}Y_p^{1+\nu}Z_p^{-2\nu p}-T^{-1}Y_p .
\end{equation}
Substituting \eqref{eq:nashG2} into \eqref{eq:absorbed} yields
\begin{equation}\label{eq:absorbed2}
\begin{aligned}
\E_\rho(e^{-\psi_p}G_{p,t},e^{\psi_p}G_{p,t}^{2p-1})
&\ge \frac{c}{p}\,T^{-1}\mathcal V_{x,R,T}^{\nu}Y_p^{1+\nu}Z_p^{-2\nu p}\\
&\quad-Cp^{2\beta+1}K Y_p-\frac{C}{p}T^{-1}Y_p ,
\end{aligned}
\end{equation}
and substituting \eqref{eq:absorbed2} into \eqref{eq:Yderivative} gives
\begin{equation}\label{eq:iterationODE}
Y_p'(t)\le-c\,T^{-1}\mathcal V_{x,R,T}^{\nu}Y_p^{1+\nu}Z_p^{-2\nu p}
+Cp^{2\beta+2 }(T^{-1}+K)Y_p ,
\end{equation}
where we absorbed the constants into $c$ and $C$.

Define
\begin{equation}\label{eq:Wp}
W_p(T)=\sup_{0<t\le T}\Big(\frac tT\Big)^{\frac{p-2}{2\nu p}}Z_p(t).
\end{equation}
Hence, for every $0<t\le T$,
\begin{equation}\label{eq:Zbound}
Z_p(t)^{-2\nu p}\ge W_p(T)^{-2\nu p}\Big(\frac tT\Big)^{p-2},
\end{equation}
Substituting \eqref{eq:Zbound} into \eqref{eq:iterationODE}, we obtain
\begin{equation}\label{eq:iterationODE2}
Y_p'(t)\le-\beta_p\,W_p(T)^{-2\nu p}\,t^{p-2}Y_p^{1+\nu}+K_0Y_p,
\end{equation}
with
\begin{equation*}
\beta_p=c\,\mathcal V_{x,R,T}^{\nu}T^{-(p-1)},
\qquad
K_0=Cp^{2\beta+2}(T^{-1}+K).
\end{equation*}

Applying Lemma~\ref{lem:ODE} with
\begin{equation*}\label{eq:ODEparams}
q=p,\quad \theta=\nu,\quad \ell=2\beta+2,\quad
b=c\mathcal V_{x,R,T}^{\nu}T^{-(p-1)},\quad
w=W_p(T)^{2p},\quad K_0=Cp^{2\beta+2}(T^{-1}+K),
\end{equation*}
we obtain
\begin{equation}\label{eq:ODEresult}
Y_p(t)\le\Big(\frac{Cp^{2\beta+2}}{\nu\beta_p}\Big)^{1/\nu}t^{-(p-1)/\nu}
e^{K_0p^{-(2\beta+2)}t}W_p(T)^{2p}.
\end{equation}
By \eqref{eq:Zidentity}, taking the $2p$-th root of \eqref{eq:ODEresult} yields
\begin{align}
Z_{2p}(t)&\le\Big(\frac{Cp^{2\beta+2}}{\nu\beta_p}\Big)^{\frac1{2p\nu}}
t^{-\frac{p-1}{2p\nu}}e^{\frac{K_0p^{{\color{blue}-(2\beta+2)}}t}{2p}}W_p(T)\nonumber\\&=
\big(Cp^{2\beta+2}\mathcal V_{x,R,T}^{-\nu}\big)^{\frac1{2p\nu}}
\Big(\frac tT\Big)^{-\frac{p-1}{2p\nu}}e^{\frac{K_0p^{{\color{blue}-(2\beta+2)}}t}{2p}}W_p(T)\nonumber\\
&\le\big(Cp^{2\beta+2}\mathcal V_{x,R,T}^{-\nu}\big)^{\frac1{2p\nu}}
\Big(\frac tT\Big)^{-\frac{p-1}{2p\nu}}e^{\frac{C(1+KT)}{2p}}W_p(T).\label{eq:root}
\end{align}

Since $\frac{2p-2}{2\nu(2p)}=\frac{p-1}{2p\nu}$, we conclude that
\begin{equation}\label{eq:recursive}
W_{2p}(T)\le\big(Cp^{2\beta+2}\mathcal V_{x,R,T}^{-\nu}\big)^{\frac1{2p\nu}}
e^{\frac{C(1+KT)}{2p}}W_p(T).
\end{equation}

Multiplying \eqref{eq:recursive} over $p=2,4,\dots,2^n$ and using \eqref{eq:W2}, we get
\begin{equation}\label{eq:Wprod}
\begin{aligned}
W_{2^{n+1}}(T)&\le W_2(T)\prod_{j=1}^{n}\left\{
\big[C(2^j)^{2\beta+2}\mathcal V_{x,R,T}^{-\nu}\big]^{\frac1{2\nu2^j}}
e^{\frac{C(1+KT)}{2\cdot2^j}}\right\}\\
&\le C\mathcal V_{x,R,T}^{-(1-2^{-n})/2}e^{CKT}\|f\|_2 ,
\end{aligned}
\end{equation}
where we use $\sum_{j=1}^n2^{-j}=1-2^{-n}$ and the fact that
$$
\sum_{j\ge1}\frac1{2^j}=1,\qquad
\sum_{j\ge1}\frac{j}{2^j}=2<\infty.
$$

Since $Z_{2p}(T)\le W_{2p}(T)$, we have
\begin{equation}\label{eq:Zbound2}
\big\|G_{p,T}\big\|_{2p}=Z_{2p}(T)\le C\mathcal V_{x,R,T}^{-(1-1/p)/2}e^{CKT}\|f\|_2
\qquad\text{for }p=2,4,\dots .
\end{equation}
It remains to pass to the limit $p\to\infty$. Put $b_p=e^{-(1-1/p)L_p}e^{\lambda\phi_p}$ and $b=e^{-L}e^{\lambda\Psi}$. We have $b_p\to b$ almost everywhere and $0\le b_p\le e^\lambda$. Also $v_p=Q_T(e^{-\lambda\phi_p}f)\to v=Q_T(e^{-\lambda\Psi}f)$ in $L^2$ by uniform convergence of $\phi_p$ and contractivity. Hence $G_{p,T}\to g:=bv$ in $L^2$, since $\norm{b_pv_p-bv}_2\le e^\lambda\norm{v_p-v}_2+\norm{(b_p-b)v}_2$ and the last term tends to zero by dominated convergence. For any $0<\eta<\|g\|_\infty$, choose $a$ with $\eta<a<\|g\|_\infty$. Then the set $E=\{|g|>a\}$ has positive finite measure. For all sufficiently large $p$, $|G_{p,T}|>\eta$ on a subset of $E$ of measure at least $\mu(E)/2$. Thus $\|G_{p,T}\|_{2p}\ge\eta(\mu(E)/2)^{1/(2p)}$. Letting $p\to\infty$ along dyadic values and then $\eta\uparrow\|g\|_\infty$, we have
\[
\big\|e^{-L}e^{\lambda\Psi}Q_T(e^{-\lambda\Psi}f)\big\|_\infty
\le\liminf_{p\to\infty}\big\|G_{p,T}\big\|_{2p}
\le C\mathcal V_{x,R,T}^{-1/2}e^{CKT}\|f\|_2 .
\]
For general $f\in L^2$, apply the estimate to $|f|\wedge n$ and use positivity and monotone convergence. This proves \eqref{eq:w2inf}.
\end{proof}

\subsection{From the operator bound to the kernel}\label{sec:twoanchor}

It remains to convert the operator bound \eqref{eq:w2inf} into a pointwise bound for $q_T$.

\begin{proposition}\label{prop:Davies}
For each fixed $T>0$ and $\rho>0$, for $\mu\times\mu$-almost every pair $x\ne y$ with $R=d(x,y)$, $T\le c\,R^\beta$ and $0<\rho\le c\,R$, the following holds for all $\lambda\ge1$:
\begin{equation}\label{eq:qDavies}
q_T(x,y)\le\frac{C(R/T^{1/\beta})^{\alpha}}{\sqrt{V(x,R)V(y,R)}}
\exp\left\{CT\left[\rho^{-\beta}+R^{-\beta}(1+\lambda)^{2\beta+2} e^{C\lambda\rho/R}\right]-\lambda\right\}.
\end{equation}
If $j\equiv0$, the same estimate holds for $p_T$ without the restriction on $\rho$, with the expression in square brackets replaced by $R^{-\beta}(1+\lambda)^{2\beta+2}$.
\end{proposition}
\begin{proof}
We apply \eqref{eq:w2inf} at time $T/2$ with the two signs of the same phase. For the negative sign, replace $\lambda\phi_p$ by $-\lambda\phi_p$ throughout. The energy and oscillation estimates and the orbit comparison are unchanged.

First take centres $a$ in a countable dense subset of $M$, positive rational scales $r$ and rational $\lambda\ge1$ satisfying the parameter restrictions at scale $r$. For each choice, the operator bound gives the corresponding $L^2$ bound on the kernel rows almost everywhere. Indeed, test it on a countable dense subset of the non-negative cone of $L^2$ and use Fatou's lemma along almost everywhere convergent subsequences to extend the bound to all non-negative test functions. By $L^2$ duality this bounds the row norm. We may thus discard a common null set for both signs and all these choices.

Choose the constant $c\le1$ in the statement sufficiently small. Now put $R=d(x,y)>0$ and choose
$a,r$ as above with $d(a,x)<R/8$ and $9R/8<r<3R/2$. For the weights centred at $a$ at scale $r$ we have $L(x)=L(y)=0$, $\Psi(x)=1$ and $\Psi(y)=0$. By (VD), $V(a,r)\asymp V(x,R)\asymp V(y,R)$, and the value of $K$ at scale $r$ is at most its value at scale $R$. Thus for almost every such pair the positive sign gives
\begin{align}
\norm{q_{T/2}(x,\cdot)\,e^{\lambda(\Psi(x)-\Psi(\cdot))}}_2\le C\mathcal V_{x,R,T/2}^{-1/2}e^{CKT}.
\end{align}

By symmetry, the negative sign at $y$ gives
\[
\norm{q_{T/2}(\cdot,y)\,e^{\lambda(\Psi(\cdot)-\Psi(y))}}_2\le C\mathcal V_{y,R,T/2}^{-1/2}e^{CKT}.
\]
\begin{samepage}Since $\Psi(x)-\Psi(y)=1$, the product of the two exponential factors is $e^{\lambda}$. By the semigroup property and the Cauchy-Schwarz inequality,
\begin{align*}
q_T(x,y)&=\int_M q_{T/2}(x,z)q_{T/2}(z,y)\,d\mu(z)\\
&\le\norm{q_{T/2}(x,\cdot)e^{\lambda(\Psi(x)-\Psi(\cdot))}}_2\,
\norm{q_{T/2}(\cdot,y)e^{\lambda(\Psi(\cdot)-\Psi(y))}}_2\,e^{-\lambda}\\
&\le C\mathcal V_{x,R,T/2}^{-1/2}\mathcal V_{y,R,T/2}^{-1/2} e^{2CKT-\lambda}\\
&\le\frac{C2^{\alpha/\beta}(d(x,y)/T^{1/\beta})^{\alpha}}{\sqrt{V(x,d(x,y))V(y,d(x,y))}}e^{2CKT-\lambda}.
\end{align*}\end{samepage}
By continuity of the right-hand side in $\lambda$, this proves \eqref{eq:qDavies} for all $\lambda\ge1$. When $j\equiv0$, use the strongly local value of $K$ throughout.
\end{proof}

\section{Heat kernel upper bounds}\label{sec:heat}

We now prove the forward implications of Theorems~\ref{thm:nonlocal} and~\ref{thm:local}.

\subsection{The Meyer decomposition}\label{sec:meyer}

Assume (i) of Theorem~\ref{thm:nonlocal} in this subsection. The Meyer decomposition below produces an error term containing $V(w,\rho)^{-1}$ at an intermediate point $w$. To return this volume to the starting point $x$ we need the following estimate for the truncated semigroup.

\begin{lemma}\label{lem:moving}
Let $w_\rho(z)=V(z,\rho)^{-1}$, with $Q_sw_\rho$ defined by monotone approximation from non-negative $L^2$ functions. Then for every $s,\rho>0$ and $\mu$-almost every $x\in M$,
\begin{equation}\label{eq:movingvolume}
Q_sw_\rho(x)\le C e^{Cs/\rho^\beta}w_\rho(x).
\end{equation}
\end{lemma}
\begin{proof}
It suffices to prove the estimate for $s\le\rho^\beta$; the general case follows by writing the time interval as at most $1+s/\rho^\beta$ intervals of length at most $\rho^\beta$ and iterating the almost everywhere estimate \eqref{eq:movingvolume} together with $Q_{s_1+s_2}=Q_{s_1}Q_{s_2}$, extended to non-negative functions by monotone convergence.

Assume $s\le\rho^\beta$. Fix $K_1$ large, put $R_j=2^jK_1\rho$ and $A_j=\{R_j\le d(x,z)<2R_j\}$. On $A_j$ we have $d(x,z)\asymp R_j$ and hence $V(z,R_j)\asymp V(x,R_j)$. Apply Proposition~\ref{prop:Davies} with $T=s$, $R=d(x,z)$ and $\lambda=A\log(R_j^\beta/s)$, where $A\beta>2\alpha$. Take $K_1$ large enough that $K_1^{-\beta}\le c$, $K_1^{-1}\le c$ and $A\beta\log K_1\ge1$. With $u=R_j^\beta/s$, the distance-dependent positive term in the exponent is bounded by a constant times
\[
sR_j^{-\beta}(1+\lambda)^{2\beta+2} e^{C\lambda\rho/R_j}
\le Cu^{-1/2}(1+\log u)^{2\beta+2}\le C,
\]
provided $CA/K_1\le1/2$, which we ensure by increasing $K_1$. Also $s\rho^{-\beta}\le1$. Hence for almost every $x$ and almost every $z$ in the indicated annulus,
\[
q_s(x,z)\le C\,V(x,R_j)^{-1}\Big(\frac{R_j^\beta}{s}\Big)^{\alpha/\beta-A},
\qquad z\in A_j .
\]
By \eqref{eq:volcompare}, $w_\rho(z)\le C(R_j/\rho)^{\alpha}V(x,R_j)^{-1}$ on $A_j$, and $\mu(A_j)\le CV(x,R_j)$. Therefore
\[
\int_{A_j}q_s(x,z)w_\rho(z)\dd\mu(z)
\le\frac{C}{V(x,\rho)}\Big(\frac{R_j}{\rho}\Big)^{2\alpha-A\beta},
\]
where we used $(R_j^\beta/s)^{\alpha/\beta-A}\le(R_j/\rho)^{\alpha-A\beta}$ since $s\le\rho^\beta$ and $\alpha/\beta-A<0$, and $V(x,R_j)\ge V(x,\rho)$. Since $2\alpha-A\beta<0$, the sum over $j$ converges. On the ball $B(x,K_1\rho)$ we use $w_\rho(z)\le Cw_\rho(x)$ and $Q_s\one\le1$. Summing over $j$ gives
\[
\int_{d(x,z)\ge K_1\rho}q_s(x,z)w_\rho(z)\,d\mu(z)
\le\frac{C}{V(x,\rho)}\sum_{j\ge0}\Big(\frac{R_j}{\rho}\Big)^{2\alpha-A\beta}
=\frac{C}{V(x,\rho)},
\]
and the near ball gives the same bound. This proves \eqref{eq:movingvolume} for $s\le\rho^\beta$, and hence for all $s$.
\end{proof}

We now remove the truncation. Let
\[
\kappa_\rho(x)=\int_{d(x,y)\ge\rho}J(x,y)\dd\mu(y),\qquad
K_\rho f(x)=\int_{d(x,y)\ge\rho}J(x,y)f(y)\dd\mu(y).
\]
Then $\mathcal L=L_\rho+\kappa_\rho-K_\rho$ on the common operator domain, and $\kappa_\rho\le C\rho^{-\beta}$ by \eqref{eq:tailJ}. The operator $K_\rho$ is bounded on $L^2$ with norm at most $C\rho^{-\beta}$, by the Lemma \ref{lem:schur}. The Duhamel formula gives
\begin{equation}\label{eq:duhamel}
P_t=Q_t+\int_0^tQ_s(K_\rho-\kappa_\rho)P_{t-s}\dd s .
\end{equation}
For non-negative $f$ the term $-\kappa_\rho$ is non-positive, so
\begin{equation}\label{eq:duhamelneg}
P_tf\le Q_tf+\int_0^tQ_sK_\rho P_{t-s}f\dd s .
\end{equation}

Compare \cite[(4.34) and Proposition 4.24]{CKW} under the hypotheses there. We give an analytic proof using Lemma~\ref{lem:moving}.
\begin{lemma}\label{lem:meyer}
For every $t,\rho>0$ and $\mu\times\mu$-almost every $(x,y)$,
\begin{equation}\label{eq:meyer}
p_t(x,y)\le q_t(x,y)+\frac{Ct}{V(x,\rho)\rho^\beta}e^{Ct/\rho^\beta}.
\end{equation}
\end{lemma}
\begin{proof}
Testing \eqref{eq:duhamelneg} against indicators in both variables and using Tonelli gives the integral inequality on all rectangles of finite measure. On each product of two bounded balls both measures are finite by the $L^2$ bounds. The inequality extends first to finite disjoint unions of rectangles and then, by the monotone class theorem, to all Borel subsets of that product. Exhausting $M$ by balls gives, almost everywhere,
\[
p_t(x,y)\le q_t(x,y)+\int_0^t\int q_s(x,w)\int_{d(w,z)\ge\rho}J(w,z)p_{t-s}(z,y)\dd\mu(z)\dd\mu(w)\dd s .
\]
For the removed jumps, $J(w,z)\le C/(V(w,\rho)\rho^\beta)$ by \eqref{eq:jupper}. Integrating first in $z$ and then in $w$,
\[
\int_{d(w,z)\ge\rho}J(w,z)p_{t-s}(z,y)\,d\mu(z)
\le\frac{C}{V(w,\rho)\rho^\beta}\int_M p_{t-s}(z,y)\,d\mu(z)
\le\frac{C}{V(w,\rho)\rho^\beta}.
\] Also $\int p_{t-s}(z,y)\dd\mu(z)\le1$ by symmetry and sub-Markovianity. Hence the inner integral is at most $C/(V(w,\rho)\rho^\beta)$, and Lemma~\ref{lem:moving} and Fubini's theorem give
\[
p_t(x,y)\le q_t(x,y)+\frac{C}{\rho^\beta}\int_0^tQ_sw_\rho(x)\dd s
\le q_t(x,y)+\frac{Ct}{V(x,\rho)\rho^\beta}e^{Ct/\rho^\beta}. \qedhere
\]
\end{proof}

\subsection{Proof of Theorem~\ref{thm:nonlocal}}\label{sec:stable}

We prove the implication (i)$\Rightarrow$(ii) of Theorem~\ref{thm:nonlocal}. Let $z=d(x,y)^\beta/t$.

\begin{proof}[Proof of Theorem~\ref{thm:nonlocal}, (i)$\Rightarrow$(ii)]
Assume first that $z\ge z_0$, with $z_0$ large. Put $D=d(x,y)$ and $\lambda=A\log z$, where $A>\alpha/\beta+2$. Choose $0<\eta\le c$ so that $CA\eta<1/2$, and $z_0$ so that $z_0^{-1}\le c$ and $A\log z_0\ge1$. For fixed $t$, take the common full-measure set of Proposition~\ref{prop:Davies} and Lemma~\ref{lem:meyer} for $\rho\in\{2^n:n\in\mathbb Z\}$, and choose such a $\rho$ with $\eta D/2<\rho\le\eta D$. Then
\[
td(x,y)^{-\beta}(1+\lambda)^{2\beta+2} e^{C\lambda\rho/d(x,y)}
\le z^{-1}(1+A\log z)^{2\beta+2} z^{CA\eta}
\le Cz^{-1/2}(1+\log z)^{2\beta+2}\le C,
\]
and $t\rho^{-\beta}\le(2/\eta)^\beta z^{-1}\le C$. Proposition~\ref{prop:Davies} and volume comparison give
\[
q_t(x,y)\le C\,V(x,d(x,y))^{-1}z^{\alpha/\beta-A}
\le\frac{Ct}{V(x,d(x,y))d(x,y)^\beta},
\]
because $A>\alpha/\beta+2$ and $t\le d(x,y)^\beta$. By \eqref{eq:Vmonotone}, $V(x,\rho)\asymp V(x,D)$, so the error in Lemma~\ref{lem:meyer} is at most $Ct/(V(x,D)D^\beta)$. Adding it gives this last bound for $p_t$ as well.

In the near region $d(x,y)\le z_0^{1/\beta}t^{1/\beta}$, the on-diagonal bound and \eqref{eq:twodue} give
\[
p_t(x,y)\le\frac{C}{\sqrt{V(x,t^{1/\beta})V(y,t^{1/\beta})}}.
\]
This bound holds globally. In the near region, $V(x,d(x,y))\le C V(x,t^{1/\beta})\asymp V(y,t^{1/\beta})$ for $x\ne y$, and $d(x,y)^\beta\le z_0t$, so it also implies the second bound below. Combining the two regions, we obtain
\begin{align*}
p_t(x,y)&\le C\frac{1}{\sqrt{V(x,t^{1/\beta})V(y,t^{1/\beta})}} \wedge \frac{Ct}{V(x,d(x,y))d(x,y)^\beta}\\
&\le C\frac{1}{\sqrt{V(x,t^{1/\beta})V(y,t^{1/\beta})}} \wedge \frac{Ct}{\sqrt{V(x,d(x,y))V(y,d(x,y))}\,d(x,y)^\beta}
\end{align*}
where we use \eqref{eq:volcompare} with both radii equal to $d(x,y)$ in the second inequality. Hence, we obtain the conclusion.
\end{proof}

\begin{proof}[Proof of Theorem~\ref{thm:nonlocal}, (ii)$\Rightarrow$(i)]
The argument following Definition~\ref{def:hk} gives \eqref{eq:due}. Write $D=d(x,y)$. For non-negative $f,g\in\F\cap C_c(M)$ with disjoint supports, \eqref{eq:jump}, symmetry and \eqref{eq:ue} give
\[
2\int f(x)g(y)\,dj(x,y)=-\E(f,g)
=\lim_{s\downarrow0}s^{-1}\ip{P_sf}{g}
\le C\iint_{x\ne y}\frac{f(x)g(y)}{V(x,D)D^\beta}\,d\mu(x)d\mu(y).
\]
On any two relatively compact open sets with disjoint closures, regularity extends this inequality to non-negative continuous tests compactly supported in the respective sets. Indeed, subtracting the uniform approximation error and taking the positive part preserves the support restriction. Both measures are finite on this product, since the closures are compact and have positive distance. Approximation gives the inequality on rectangles, hence on finite disjoint unions of rectangles and then on all Borel subsets by the monotone class theorem. Countably many such products cover the complement of the diagonal. Thus $2j$ has a density satisfying \eqref{eq:jupper} almost everywhere. By symmetry we may choose a symmetric version, set to zero on a symmetric exceptional set.

For (CIB), dyadic summation of the second term in \eqref{eq:ue} as in \eqref{eq:tailJ} gives
\[
\int_{d(x,y)\ge a}p_s(x,y)\,d\mu(y)\le Cs a^{-\beta}
\]
for each $a,s>0$ and almost every $x$. For the balls in Definition~\ref{def:cib}, put $B=B(x_0,R+r/2)$, $t=\delta r^\beta$ and
\[
v=t^{-1}\int_0^t P_s\one_B\,ds\in\operatorname{Dom}(\mathcal L),
\qquad \mathcal L v=t^{-1}(\one_B-P_t\one_B).
\]
By conservativeness and the tail bound with $a=r/4$, choosing $C4^\beta\delta\le1/4$ gives $0\le v\le1$, $v\ge3/4$ on $B(x_0,R+r/4)$ and $v\le1/4$ on $\{d(x_0,\cdot)>R+3r/4\}$ almost everywhere. Here we use Fubini in $s$ and $x$. The inequalities hold quasi-everywhere on these open sets for the quasi-continuous version, since multiplying each positive part of a violation by a form cutoff supported there gives the zero element of $\F$, and countably many such cutoffs suffice by regularity. For instance, for a cutoff $\eta$ supported in the inner open set, $\eta(3/4-v)_+=(3/4)\eta-\eta(v\wedge 3/4)\in\F$. Thus $\phi=1\wedge 2(v-1/4)_+$ is a cutoff.

For $u\in\F\cap L^\infty$ put $I=\int u^2\,d\Gamma(v)$. By the energy measure identity (or directly by the decomposition),
\[
I=\ip{\mathcal L v}{u^2v}-\tfrac12\E(v^2,u^2)
\le t^{-1}\norm u_2^2+2\sqrt{I\E(u,u)}.
\]
Indeed, use the local product rule and Cauchy-Schwarz, and for the jump part use $|v(x)^2-v(y)^2|\le2|v(x)-v(y)|$, $(u(x)+u(y))^2\le2(u(x)^2+u(y)^2)$ and symmetry. Since $d\Gamma(\phi)\le4\,d\Gamma(v)$, Young's inequality yields \eqref{eq:cib} with $C_1=16$ and $C_2=8/\delta$.
\end{proof}

\subsection{Proof of Theorem~\ref{thm:local}}\label{sec:localcase}

We now assume $j=0$ and prove the implication (i)$\Rightarrow$(ii) of Theorem~\ref{thm:local}. In the local case of Proposition~\ref{prop:Davies}, $K=d(x,y)^{-\beta}(1+\lambda)^{2\beta+2}$. Thus for $0<t\le c d(x,y)^\beta$ and $\lambda\ge1$,
\begin{equation}\label{eq:localdavies}
p_t(x,y)\le\frac{C(d(x,y)/t^{1/\beta})^{\alpha}}{\sqrt{V(x,d(x,y))V(y,d(x,y))}}
\exp\left[Ctd(x,y)^{-\beta}(1+\lambda)^{2\beta+2}-\lambda\right].
\end{equation}
The Lemma below follows the corresponding argument in \cite[Lemma 3.5]{HL}, with the power normalization replaced by the volume doubling.

\begin{lemma}\label{lem:selfimprove}
	Assume that condition $(VD)$ holds. If the heat kernel $p_t(x,y)$ satisfies
	\begin{equation}\label{eq:weakHK}
	p_t(x,y)\le\frac{C}{\sqrt{V(x,t^{1/\beta})V(y,t^{1/\beta})}}\exp\left(-c\left(\frac{d(x,y)}{t^{1/\beta}}\right)^{\frac{\beta}{2\beta+1}}\right).
	\end{equation}
	for each $t>0$ and $\mu\times\mu$-almost every $(x,y)$, where $\beta>1$ and $C,c>0$ are independent of $t,x,y$, then it also satisfies $(\mathrm{UE}_{\mathrm{loc}})$.
\end{lemma}

\begin{proof}

Put $\sigma_0=\beta/(2\beta+1)$. We prove one improvement step assuming \eqref{eq:weakHK} with the exponent replaced by any $0<\sigma\le1$, starting with $\sigma=\sigma_0$. We claim that for small $a>0$,
\begin{equation}\label{eq:exp-moment}
	\int_M e^{a(d(x,z)/t^{1/\beta})^\sigma}p_t(x,z)\,d\mu(z)\le C
\end{equation}
for all $t>0$ and $\mu$-almost all $x$. To see this, split the integral into the ball $B(x,t^{1/\beta})$ and the annuli $A_k=\{2^kt^{1/\beta}\le d(x,z)<2^{k+1}t^{1/\beta}\}$, $k\ge0$. On the ball the integral of $p_t(x,\cdot)$ is at most one, and $e^a\le C$. On $A_k$, the current bound \eqref{eq:weakHK} gives
\[
p_t(x,z)\le Ce^{-c2^{k\sigma}}\big(V(x,t^{1/\beta})V(z,t^{1/\beta})\big)^{-1/2}.
\]
By \eqref{eq:vd}, $V(x,t^{1/\beta})\le C2^{k\alpha}V(z,t^{1/\beta})$, and $\mu(A_k)\le V(x,2^{k+1}t^{1/\beta})\le C2^{k\alpha}V(x,t^{1/\beta})$; hence
\begin{equation}\label{eq:annulusmass}
	\int_{A_k}p_t(x,z)\,d\mu(z)\le C2^{3k\alpha/2}e^{-c2^{k\sigma}} .
\end{equation}
Since $(d/t^{1/\beta})^\sigma\le2^{(k+1)\sigma}$ on $A_k$, choosing $0<a\le c/4$ gives
\[
\int_{A_k}e^{a(d/t^{1/\beta})^\sigma}p_t(x,z)\,d\mu(z)
\le C2^{3k\alpha/2}e^{-c'2^{k\sigma}},
\]
and the sum over $k$ converges uniformly in $x$. Together with the near ball this proves \eqref{eq:exp-moment}.

Fix an integer $k\ge1$ and put $h=t/k$. By the semigroup identity,
\begin{equation}\label{eq:kernelproduct}
	p_t(x,y)=\int_{M^{k-1}}p_h(x,z_1)p_h(z_1,z_2)\cdots p_h(z_{k-1},y)\,d\mu(z_1)\cdots d\mu(z_{k-1}).
\end{equation}
For $0<\sigma\le1$ the function $s\mapsto s^\sigma$ is subadditive, so for every chain $x=z_0,z_1,\dots,z_k=y$,
\[
\big(d(x,y)\big)^\sigma\le\Big(\sum_{i=1}^kd(z_{i-1},z_i)\Big)^\sigma
\le\sum_{i=1}^kd(z_{i-1},z_i)^\sigma .
\]
Let $f_i(z_{i-1},z_i)=e^{a(d(z_{i-1},z_i)/h^{1/\beta})^\sigma}p_h(z_{i-1},z_i)$. On the set where $d(x,y)\ge \varrho$ we have $\sum_id(z_{i-1},z_i)\ge d(x,y)\ge \varrho$, hence
\begin{equation}\label{eq:subaddchain}
	e^{a(\varrho/h^{1/\beta})^\sigma}\le e^{a(\sum_id(z_{i-1},z_i)/h^{1/\beta})^\sigma}
	\le\prod_{i=1}^k e^{a(d(z_{i-1},z_i)/h^{1/\beta})^\sigma}.
\end{equation}
Multiplying \eqref{eq:kernelproduct} by $e^{a(\varrho/h^{1/\beta})^\sigma}$, inserting \eqref{eq:subaddchain} and extending the integral to all of $M^k$, we obtain
\begin{equation}\label{eq:massineq}
	e^{a(\varrho/h^{1/\beta})^\sigma}\int_{d(x,y)\ge \varrho}p_t(x,y)\,d\mu(y)
	\le\int_{M^k}\prod_{i=1}^kf_i(z_{i-1},z_i)\,d\mu(z_1)\cdots d\mu(z_{k-1})\,d\mu(y).
\end{equation}
We now integrate the right-hand side successively in $y=z_k,z_{k-1},\dots,z_1$. By \eqref{eq:exp-moment} applied at time $h$ and at the point $z_{i-1}$,
\begin{equation}\label{eq:momentuniform}
	\int_Mf_i(z_{i-1},z)\,d\mu(z)=\int_Me^{a(d(z_{i-1},z)/h^{1/\beta})^\sigma}p_h(z_{i-1},z)\,d\mu(z)\le C
\end{equation}
for almost every $z_{i-1}$ with a uniform constant. Integrating first in $y$, then in $z_{k-1}$, and so on, each of the $k$ integrations contributes at most $C$, and therefore
\begin{equation}\label{eq:massbound}
	\int_{d(x,y)\ge \varrho}p_t(x,y)\,d\mu(y)\le C^k e^{-a(\varrho/h^{1/\beta})^\sigma}.
\end{equation}
Since $h^{1/\beta}=t^{1/\beta}k^{-1/\beta}$, we have $(\varrho/h^{1/\beta})^\sigma=k^{\sigma/\beta}(\varrho/t^{1/\beta})^\sigma$, and
\begin{equation}\label{eq:analyticchernoff}
	\int_{d(x,y)\ge \varrho}p_t(x,y)\,d\mu(y)
	\le C^k e^{-a k^{\sigma/\beta}(\varrho/t^{1/\beta})^\sigma}
	\qquad(\varrho>0) .
\end{equation}

For fixed $t$, the kernel product identity for almost every $y$ and the moment estimates hold on a common full-measure set of $x$ for all integers $k$. Thus \eqref{eq:analyticchernoff} holds there for all $\varrho>0$. Write $A=(\varrho/t^{1/\beta})^\sigma$. The right-hand side of \eqref{eq:analyticchernoff} is $\exp(C_1k-aAk^{\sigma/\beta})$. Choose
\begin{equation}\label{eq:kchoice}
	k=\Big\lfloor\varepsilon A^{\frac{\beta}{\beta-\sigma}}\Big\rfloor
\end{equation}
with $\varepsilon>0$ so small that $C_1\varepsilon\le(a/2)(\varepsilon/2)^{\sigma/\beta}$, where $C_1=\log C$ with $C\ge1$. Writing $H=A^{\beta/(\beta-\sigma)}$, we have $\varepsilon H/2\le k\le\varepsilon H$ when $\varepsilon H\ge2$. Hence $C_1k-aAk^{\sigma/\beta}\le-(a/2)(\varepsilon/2)^{\sigma/\beta}H$, and
\begin{equation}\label{eq:improvedtail}
	\int_{d(x,y)\ge \varrho}p_t(x,y)\,d\mu(y)\le e^{-c(\varrho/t^{1/\beta})^{\sigma'}},
	\qquad
	\sigma'=\frac{\sigma\beta}{\beta-\sigma},
\end{equation}
for $\varrho\ge b_0t^{1/\beta}$, where $b_0=1\vee(2/\varepsilon)^{(\beta-\sigma)/(\sigma\beta)}$.

Write $p_{2t}(x,y)=\int_Mp_t(x,z)p_t(z,y)\,d\mu(z)$ and put $\varrho=d(x,y)/2$. First suppose $\varrho\ge b_0t^{1/\beta}$. Every $z$ satisfies $d(x,z)\ge \varrho$ or $d(y,z)\ge \varrho$, so the integral is bounded by the sum of two pieces, and the two are treated in the same way. On the first region, $d(z,y)\le3d(z,x)$, and by the current bound \eqref{eq:weakHK},
\[
p_t(z,y)\le\frac{C}{\sqrt{V(z,t^{1/\beta})V(y,t^{1/\beta})}}\le\frac{C}{V(y,t^{1/\beta})}\Big(1+\frac{d(x,z)}{t^{1/\beta}}\Big)^{\alpha/2},
\]
where we used $V(y,t^{1/\beta})\le C(1+(t^{1/\beta}+d(z,y))/t^{1/\beta})^{\alpha}V(z,t^{1/\beta})$ and $d(z,y)\le3d(x,z)$. Splitting $\{d(x,z)\ge \varrho\}$ into the annuli $A_j=\{2^j\varrho\le d(x,z)<2^{j+1}\varrho\}$, using the mass bound \eqref{eq:improvedtail} on each of them and absorbing $(1+2^{j+1}\varrho/t^{1/\beta})^{\alpha/2}$ into half of the exponential decay before summing over $j$, we get
\begin{equation}\label{eq:firstregion}
	\int_{d(x,z)\ge \varrho}p_t(x,z)p_t(z,y)\,d\mu(z)\le\frac{C}{V(y,t^{1/\beta})}e^{-c'(\varrho/t^{1/\beta})^{\sigma'}} .
\end{equation}
The second region gives the same bound with $V(y,t^{1/\beta})$ replaced by $V(x,t^{1/\beta})$. Since $V(x,t^{1/\beta})\asymp V(y,t^{1/\beta})$ up to the factor $(1+d(x,y)/t^{1/\beta})^{\alpha}$, and this factor is absorbed by the exponential, we obtain
\begin{equation}\label{eq:recovered}
	p_{2t}(x,y)\le\frac{Ce^{-c(d(x,y)/t^{1/\beta})^{\sigma'}}}{\sqrt{V(x,t^{1/\beta})V(y,t^{1/\beta})}} .
\end{equation}

 When $\varrho<b_0t^{1/\beta}$, \eqref{eq:recovered} follows from the current bound at $2t$ with an enlarged constant. Setting $s=2t$ and using (VD) to compare the volumes at $t^{1/\beta}$ and $s^{1/\beta}$ gives the same form as \eqref{eq:weakHK} at time $s$ with exponent $\sigma'$. Since
\[
\frac1{\sigma'}=\frac1\sigma-\frac1\beta,
\qquad
\frac1{\sigma_0}=2+\frac1\beta,
\]
the reciprocals decrease by $1/\beta$ at each improvement, so after at most $\lceil\beta\rceil+1$ applications the exponent reaches or exceeds $1$. If an application produces an exponent larger than $1$, we may replace it by $1$: the function $s\mapsto s^{\sigma}$ is increasing in $\sigma$ for $s\ge1$, so a bound with exponent $1$ is weaker and therefore still valid, and for $d(x,y)\le t^{1/\beta}$ the same conclusion follows by enlarging the constant. One last application with input $\sigma=1$ gives the exponent
\[
\sigma'=\frac{1\cdot\beta}{\beta-1}=\frac{\beta}{\beta-1},
\]
which is \eqref{eq:ueloc}. This completes the proof.
\end{proof}

\begin{remark}\label{rem:selfimprove}
	Lemma~\ref{lem:selfimprove} is a self-improvement of the heat kernel estimate,
	raising the power $\beta/(2\beta+1)$ in \eqref{eq:weakHK} to the power $\beta/(\beta-1)$ in \eqref{eq:ueloc}.
\end{remark}

\begin{proof}[Proof of Theorem~\ref{thm:local}, (i)$\Rightarrow$(ii)]
Put $\sigma_0=\beta/(2\beta+1)$ and $z=d(x,y)/t^{1/\beta}$. For $z$ sufficiently large choose
\begin{equation}\label{eq:lambdachoice}
\lambda=\varepsilon z^{\beta/(2\beta+1)}=\varepsilon z^{\frac{\beta}{2\beta+1}},
\end{equation}
with $\varepsilon>0$ so small that $2^{2\beta+2} C\varepsilon^{2\beta+1}\le\frac12$. For $z\ge z_*:=\max\{1,c^{-1/\beta},\varepsilon^{-1/\sigma_0}\}$ we have $t\le c d(x,y)^\beta$ and $1+\lambda\le2\lambda$. Then
\[
z^{-\beta}\lambda^{2\beta+2}=\varepsilon^{2\beta+1}\lambda,
\]
so the positive term $Ctd(x,y)^{-\beta}(1+\lambda)^{2\beta+2}$ in the exponent of \eqref{eq:localdavies} is at most $\frac12\lambda$. The polynomial factor $z^{\alpha}$ is absorbed by $e^{-\lambda/4}$, since $z^{\alpha}e^{-\varepsilon z^{\sigma_0}/4}$ is bounded for $z\ge1$. For $z<z_*$, use \eqref{eq:twodue} and (DUE), enlarging the constant by a factor $e^{c z_*^{\sigma_0}}$. Hence
\begin{equation}\label{eq:weakstretched}
p_t(x,y)\le\frac{C}{\sqrt{V(x,t^{1/\beta})V(y,t^{1/\beta})}}\exp\left(-c\left(\frac{d(x,y)}{t^{1/\beta}}\right)^{\frac{\beta}{2\beta+1}}\right).
\end{equation}
By lemma \ref{lem:selfimprove}, we obtain UE$_{\text{loc}}$.
\end{proof}

\begin{proof}[Proof of Theorem~\ref{thm:local}, (ii)$\Rightarrow$(i)]
	Let $r=t^{1/\beta}$ and $z=d(x,y)/r$. For $z\ge1$, \eqref{eq:Vmonotone} and $z^{\alpha+\beta}e^{-cz^{\beta/(\beta-1)}}\le C$ give the second term of \eqref{eq:ue} from \eqref{eq:ueloc}. For $z\le1$ this follows by volume monotonicity, and the first term holds throughout. Thus Theorem~\ref{thm:nonlocal}, (ii)$\Rightarrow$(i), gives \eqref{eq:due} and (CIB).
\end{proof}

\appendix
\section{Auxiliary tools}\label{app:tools}

The following lemma follows from \cite[Lemma 3.4]{HL}; see also
\cite[Lemma~3.21]{CKS} and \cite[Lemma~3.7]{MS19}.

\begin{lemma}(\cite[Lemma 3.4]{HL})\label{lem:ODE}
Suppose $q>1$, $\theta>0$, $b>0$, $K_0\ge0$, and $w$ is positive and non-decreasing. Let $v>0$ be locally absolutely continuous on $(0,\infty)$ with
\[
v'\le-b\,t^{q-2}w(t)^{-\theta}v^{1+\theta}+K_0v .
\]
Then for every real $\ell\ge1$,
\begin{equation}\label{eq:odebound}
v(t)\le\left(\frac{2q^\ell}{\theta b}\right)^{1/\theta}
t^{-(q-1)/\theta}e^{K_0q^{-\ell}t}w(t).
\end{equation}
\end{lemma}

\begin{lemma}\label{lem:schur}
Let $K(x,y)\ge0$ be measurable and suppose
\[
\sup_x\int K(x,y)\dd\mu(y)\le A,\qquad
\sup_y\int K(x,y)\dd\mu(x)\le B .
\]
Then $\norm{Kf}_2\le\sqrt{AB}\norm f_2$ for all $f\in L^2$.
\end{lemma}
\begin{proof}
By Cauchy-Schwarz,
\[
|Kf(x)|^2\le\Big(\int K(x,y)\dd\mu(y)\Big)\Big(\int K(x,y)|f(y)|^2\dd\mu(y)\Big)
\le A\int K(x,y)|f(y)|^2\dd\mu(y).
\]
Integrating in $x$ and using Tonelli and the second assumption gives
\[
\norm{Kf}_2^2
\le A\int_M\Big(\int_MK(x,y)\,d\mu(x)\Big)|f(y)|^2\,d\mu(y)
\le AB\int_M|f(y)|^2\,d\mu(y)=AB\norm f_2^2 .
\]
\end{proof}

\section*{Acknowledgement}
The authors are grateful to Thierry Coulhon for raising, in a conversation with
Jiaxin Hu in 2016, the question of extending the results of \cite{HL} from the
 Ahlfors regular setting to that of the volume doubling. We also thank
Jiaxin Hu for discussing this problem and suggesting us to work on it.
Jin Gao was supported by the National Natural Science
Foundation of China (No. 12601151).

\section*{Statement of AI use}
The authors are responsible for the mathematical ideas and the structure of the paper. ChatGPT and Deepseek  were used to assist with proofreading, proof presentation, editorial
revision, and bibliographical research. The authors reviewed and edited the resulting content and take full responsibility for the publication.

\end{document}